\documentclass[11pt]{amsart}
\usepackage[a4paper,margin=26mm]{geometry}
\usepackage[T1]{fontenc}
\usepackage{lmodern}
\usepackage{amsmath,amssymb,amsthm,mathtools,mathrsfs}
\usepackage[expansion=false]{microtype}
\usepackage[hidelinks]{hyperref}
\usepackage{enumitem}
\usepackage{tikz}
\usetikzlibrary{arrows.meta}
\definecolor{mapblue}{HTML}{24608B}
\definecolor{mapdomain}{HTML}{EDF6FB}
\definecolor{mapobstacle}{HTML}{DCDDE2}
\definecolor{maporange}{HTML}{B75519}
\definecolor{mapadded}{HTML}{FBE8CB}
\newtheorem{theorem}{Theorem}[section]
\newtheorem{lemma}[theorem]{Lemma}

\theoremstyle{remark}
\newcommand{\R}{\mathbb R}\newcommand{\C}{\mathbb C}\newcommand{\Z}{\mathbb Z}
\newcommand{\im}{\operatorname{Im}}
\newcommand{\re}{\operatorname{Re}}

\newcommand{\Hp}{\mathbb H}

\newcommand{\dd}{\,\mathrm d}

\newcommand{\Zset}{\mathcal Z}
\DeclareMathOperator{\sinc}{sinc}

\numberwithin{equation}{section}
\setlist{nosep}
\allowdisplaybreaks[2]
\hypersetup{pdftitle={Paley--Wiener extremals via conformal maps},
pdfauthor={Andriy Bondarenko, Joaquim Ortega-Cerda, Danylo Radchenko, Kristian Seip},
pdfsubject={Point evaluation in Paley--Wiener spaces: uniqueness, Fourier continuation and positivity, zero expansions}}
\title[Paley--Wiener extremals via conformal maps]{Paley--Wiener extremals via conformal maps}

\author[J. Ortega-Cerd\`{a}]{Joaquim Ortega-Cerd\`{a}}
\address{Department de Matem\`{a}tiques i Inform\`{a}tica, Universitat de
Barcelona, Gran Via 585, 08007 Barcelona, Spain and
CRM, Centre de Recerca Matemàtica, Campus de Bellaterra Edifici C, 08193
Bellaterra, Barcelona, Spain}
\email{jortega@ub.edu}

\author[D. Radchenko]{Danylo Radchenko}
\address{Institut des Hautes \'{E}tudes Scientifiques, CNRS, Laboratoire Alexander Grothendieck, 35 route
de Chartres, Bures-sur-Yvette 91440, France}
\email{danradchenko@gmail.com}

\author[K. Seip]{Kristian Seip}
\address{Department of Mathematical Sciences, Norwegian University of Science and Technology (NTNU), 7491 Trondheim, Norway}
\email{kristian.seip@ntnu.no}

\thanks{Ortega-Cerd\`a was supported by grant PID2024-160033NB-I00 of the Agencia Estatal de Investigación and by 2025 SGR 00075 and the 2024 ICREA 00142 grant of the Generalitat de Catalunya. Radchenko acknowledges funding by the European Union
(ERC, FourIntExP, 101078782). Seip was supported in part by Grant 334466 of the
Research Council of Norway.}


\begin{document}
\begin{abstract}
For $0<p<\infty$, \(\varphi_p\) denotes a function of minimal \(L^p\) integral among all entire
functions of exponential type at most \(\pi\) taking the value $1$ at the
origin. As in earlier work on these extremal functions, we start from the ansatz that the positive zeros $\tau_n$ of $\varphi_p$ are close to $n+1/p-1/2$. Using in addition a first variation from a previous paper, we deduce a differential equation which reveals that \(\varphi_p\) determines a conformal map $\Psi_p$ of  the upper
half-plane whose image is explicitly described and depends only on \(p\) and the $L^p$ integral of $\varphi_p$. This shows that $\varphi_p$ is unique and even for all $p>0$. We use a reflection
argument on the image of $\Psi_p$ to prove that \(p\mapsto  p\|\varphi_p\|_p^p \) is strictly increasing on
\((0,\infty)\). 
The image of the analogous conformal map $\Upsilon_p$ built from \(|\sin\pi x|^p\) in place of $x^2|\varphi_p(x)|^p$ coincides with that of $\Psi_p$ in a half-plane, a fact implying that \((\Upsilon_p^{-1}\Psi_p)(\tau_n) = n\).
We use the function $\Upsilon^{-1}_p\Psi_p$ to continue  the Fourier transform $\widehat{\varphi}_p(\xi)=\int_{\R} \varphi_p(x) e^{-i\xi x} \dd x$ analytically, so that 
$\widehat{\varphi}_p(\xi)(\pi^2-\xi^2)^{1-2/p}$ extends analytically to the strip $-3\pi < \re \xi < 3\pi$ ; if $2/p$ is an integer, this function extends further to an entire function of exponential type. In addition, we deduce an odd asymptotic
expansion of \(\tau_n\) in powers of \((n+1/p-1/2)^{-1}\). The radius of convergence of this series is 0 unless \(2/p\) is an integer. In the latter case, with $p\le 1$, the domain of convergence is the closed disc  \(|z|\le 2p/(2-p)\). 
\end{abstract}
\maketitle
\tableofcontents

\section{Introduction}
For $0< p <\infty$, let $\varphi_p$ denote a solution to the extremal problem
\begin{equation}\label{eq:extremalproblem}
	\mathscr{M}_p \coloneqq  \inf_{f \in PW^p} \left\{\|f\|_{L^p(\mathbb R)}^p \,: \, f(0) = 1\right\},
\end{equation}
where
$PW^p$ is the Paley--Wiener $L^p$ space, i.e., the subspace of $L^p(\mathbb{R})$ consisting of entire functions of exponential type at most $\pi$. It is well known that a solution $\varphi_p$ exists for all $0<p<\infty$ and that it is unique when $p\ge 1$ \cite{LevinLubinsky}. We have trivially $\varphi_2(x)=\sinc(\pi x)$, where as usual $\sinc x := \frac{\sin{x}}{x}$, while $\varphi_1$ is the H\"{o}rmander--Bernhardsson function that was recently characterized in \cite{BORS}. The purpose of this paper is to obtain, as far as possible, a similar description as that in \cite{BORS} for all $p\neq 1$. We are also interested in the variation in $p$ and will in particular verify that $p\mapsto p\mathscr M_p$ is a strictly increasing function. The latter result will resolve what was called the monotonicity conjecture in \cite{BCOS}. 

We will build on the initial work done in \cite{BCOS}, but we will rely on a different technique than that used in \cite{BOS} which established an asymptotic expansion for the zeros of $\varphi_p$ for $1<p<\infty$, $p\neq 2$. Our starting point is the orthogonality relation
\begin{equation}\label{eq:ortho1}
 \int_\R\frac{x\, |\varphi_p(x)|^p}{x-\tau}\dd x=0,
\end{equation}
which holds at all the zeros $\tau$ of $\varphi_p$. This was established in \cite[Lemma 3.1]{BCOS} by a first variation argument; it is also known from \cite[Lemma 3.2]{BCOS} that all the zeros $\tau$ of $\varphi_p$ are real.
Our guiding heuristic is that \(x^2|\varphi_p(x)|^p\) behaves asymptotically
like a constant multiple of a shifted copy of \(|\sin\pi x|^p\). For
\(1\le p<\infty\), this is known to hold  \cite{BORS,BOS}. The periodic function \(|\sin\pi x|^p\) satisfies the analogous relation
\begin{equation}\label{eq:ortho2}
 \int_\R\frac{|\sin\pi x|^p}{x(x-n)}\dd x=0,\qquad n\in\Z\setminus\{0\}.
\end{equation}
This suggests that the two functions
\[
 G_p(z)\coloneqq z\int_\R\frac{x\,|\varphi_p(x)|^p}{x-z}\dd x
 \quad\text{and}\quad
 H_p(z)\coloneqq z\int_\R\frac{|\sin\pi x|^p}{x(x-z)}\dd x,
\]
both of which map the upper half-plane \(\Hp\) into itself, may be closely related. We note that $G_p$ and $H_p$ are the Cauchy transforms of respectively \(x^2|\varphi_p(x)|^p\) and $|\sin \pi x|^p$,
regularized at infinity. All information about \(\varphi_p\) is encoded in
\(G_p\). In particular, we will prove uniqueness of $\varphi_p$ for \(0<p<1\) by showing that two minimizers produce the same function \(G_p\).

The two orthogonality relations \eqref{eq:ortho1} and \eqref{eq:ortho2} yield first-order differential equations for respectively $G_p$ and $H_p$. In the first case, we get 
\begin{equation} \label{eq:diffeq}  \frac{G_p'(z)}{G_p(z)}=p \frac{\varphi_p'(z)}{\varphi_p(z)}+\frac{2}{z}-\frac{\mathscr M_p}{G_p(z)}.\end{equation}
This equation shows that the
primitive \(W_p\) of \(\mathscr M_p/G_p\) with \(W_p(z)=\log z+O(z)\) at the origin
satisfies
\begin{equation} \label{eq:fueq}
 \varphi_p(z)^p=\frac{G_p(z)}{\mathscr M_pz^2}e^{W_p(z)},\qquad z\in\Hp,
\end{equation}
where $\varphi_p(z)^p$ is defined in $\mathbb H$ such that $\varphi^p(0)=1$. Since \(\operatorname{Im} (\mathscr M_p/G_p)<0\), the function \(W_p\) is univalent on \(\Hp\). Moreover, since the relation between $\varphi^p(z)z^2$ and $G_p(z)$ on $\partial \mathbb H$ can be pinned down, \eqref{eq:diffeq} and \eqref{eq:fueq} identify the boundary values of $W_p$: \(W_p\) maps \(\Hp\)
conformally onto an explicit domain which depends only on \(p\) and
\(\mathscr M_p\) (see Theorem~\ref{e:cf:onto}). Since the image and the
normalization at the origin are common to all minimizers, uniqueness
follows:

\begin{theorem}\label{thm:uniqueness}
For every \(p>0\) there is a unique extremal function $\varphi_p$.
\end{theorem}

Based on the technique outlined above, we will resolve the remaining case \(0<p<1\) in Section~\ref{sec:uniqueness}. For the rest of this introduction, we will take Theorem~\ref{thm:uniqueness} for granted. Note that uniqueness immediately implies that $\varphi_p$ is an even function, since $\varphi_p(-x)$ will also be an extremal function.
 
A direct computation of $\frac{\dd \mathscr M_p}{\dd p}$, combined with a certain symmetry property of the boundary of the image of $W_p$, settles the monotonicity
conjecture of \cite{BCOS}.

\begin{theorem}\label{thm:monotonicity}
The function \(p\mapsto \mathscr M_p\) is continuously differentiable on
\((0,\infty)\). Moreover, 
\begin{equation}\label{eq:monotonicity}
 \frac{\dd}{\dd p}\left(\frac1{p\mathscr M_p}\right)
 =-\frac{\displaystyle\int_\R |\varphi_p(x)|^p(1+p\log |\varphi_p(x)|)\dd x}
              {p^2\mathscr M_p^2}<0,\qquad p>0.
\end{equation}
In particular, \(p\mapsto p \mathscr M_p\) is strictly increasing on \((0,\infty)\).
\end{theorem}
We define the Fourier transform $\widehat{f}$ of a function on $\R$ by  
\[\widehat f(\xi)\coloneqq \int_\R f(x)e^{-ix\xi}\dd x. \]
A priori, $\widehat{\varphi}_p$ is a tempered distribution supported on $[-\pi, \pi]$. However, the next theorem reveals that $\widehat{\varphi}_p$ is a bona fide $L^1$ function for all $p$, enjoying a certain weighted analytic continuation. 
\begin{theorem} \label{thm:analyticity}
For all complex $z$,
\[ \varphi_p(z)=\frac{1}{\pi} \int_{0}^{\pi} \widehat{\varphi}_p(\xi) \cos(\xi z) \dd \xi, \]
with $(\pi^2-\xi^2)^{1-\frac2p}\,\widehat{\varphi}_p(\xi)$ extending to an analytic function in the strip $|\xi|<3\pi$ that is positive at $\pm \pi$. If $2/p$ is an integer, $\widehat{\varphi}_p$ extends to an entire function of exponential type.
\end{theorem}

Much more can be proved about $\widehat{\varphi}_p$. When $p>2$, we will show that there exists a positive function \(K_p\), continuous on
\((0,\infty)\) and bounded by a constant times $y^{-2/p}e^{-\pi y}$, such that
\begin{equation}\label{eq:positive-integral}
 \widehat{\varphi}_p(\xi)=2\int_0^\infty K_p(y)\cosh(\xi y)\dd y.
\end{equation}
Hence $\widehat{\varphi}_p$ is absolutely monotonic on $[0,\pi)$, and it is, along with all its derivatives, strictly positive on \((0,\pi)\). For $0<p<2$, we can also show that $\widehat{\varphi}_p$ is positive and monotonic on $[0,\pi)$, a result that will be obtained in a forthcoming paper, in the context of the polynomial counterpart to the problems treated here.

It is known from \cite{BORS} that $\widehat{\varphi}_1$ extends to an entire function of order $\tfrac12$, a fact that can be seen by appropriately combining the methods of \cite{BORS} with our proof of Theorem~\ref{thm:analyticity}. However, when $2/p$ is an integer larger than $2$, the above growth condition on the analytic continuation of 
$\widehat{\varphi}_p(\xi)$ is likely optimal.

Theorem~\ref{thm:analyticity} and formula \eqref{eq:positive-integral} sharpen \cite[Corollary 2.1]{BOS} considerably and solve B. Green's autoconvolution problem in a precise form \cite{Green2001,GreenProblems}. We refer to the introduction of \cite{BOS} for further details about this problem. In this connection, we mention the recent work of Vergara \cite{Vergara}, who studies equilibrium measures on an interval for weighted Fourier energies. His approach, based on variations preserving positivity of the measures, yields sharp regularity and endpoint concentration results without identifying the equilibrium measures with Paley–Wiener extremals.

It is known from \cite[Theorem 1.4]{BCOS} that the zeros of $\varphi_p$ are real for all $p>0$ and simple when $p\ge \tfrac12$. We will show that the latter result also holds for all $p>0$. Taking that for granted, we let $\tau_1, \tau_2, \ldots$ denote the positive zeros of $\varphi_p$, in ascending order of magnitude. Our next result, which is known for $p=1$ by \cite[Theorem 1.2]{BORS},  concerns the distribution of these zeros. 
\begin{theorem}\label{thm:radius}
For all $p>0$, $p\neq 2$, there exist unique real coefficients $a_{p,j}$ such that
\begin{equation}\label{eq:zero-expansion}
 \tau_n=n+\frac1p-\frac12-\sum_{j=0}^N a_{p,j}(n+\tfrac1p-\tfrac12)^{-2j-1}
                         +O_N(n^{-2N-3}), \qquad N\ge0.
\end{equation}
 The radius of convergence of the corresponding power series is~$0$ unless $2/p$ is an integer. When $2/p$ is an integer,  $a_{p,j}\ge 0$ for all $j$ and the domain of convergence is the closed disc $|z|\le \tfrac{2p}{2-p} $. 
\end{theorem}

It is interesting to observe the similarity between what is revealed in Theorems~\ref{thm:analyticity} and \ref{thm:radius} and a classical phenomenon in the theory of Bessel functions. The normalized Bessel function proportional to $z^{-\nu}J_\nu(\pi z)$, with $\nu=2/p-1/2$, has the same asymptotic decay and the same leading asymptotics of its zeros as $\varphi_p$. Its Fourier transform is proportional to $(\pi^2-\xi^2)^{2/p-1}$ on $(-\pi,\pi)$ and hence extends from this interval to an entire function precisely when $2/p$ is an integer. Moreover, the classical McMahon expansion of its zeros has positive radius of convergence for exactly the same exponents.

Our approach via conformal maps is close in spirit to the theory of comb functions, as surveyed by Eremenko and Yuditskii in \cite{EY}. In the classical theory, the critical values of a real entire function are encoded in the geometry of a comb domain, and the function is recovered from a suitably normalized conformal map. In our setting, the variational identity \eqref{eq:ortho1} leads instead to a conformal map whose derivative is the reciprocal of a Herglotz function associated with the density $x^2|\varphi_p(x)|^p$. The resulting domain may be viewed as a curved analogue of a comb domain, with its geometry completely determined by $p$. In place of the classical exponential representation, by \eqref{eq:fueq}, we have
\[
z^2\varphi_p(z)^p=\frac{e^{W_p(z)}}{W_p'(z)}, \quad z\in \mathbb H.
\]

In our initial paper on Paley--Wiener extremals \cite{BCOS}, we offered 15 conjectures and some further problems. Most of these are solved by the results and methods of the present work. We now give a brief summary of the status of these problems, mentioning only those for which additional work is required. The assertion that
\begin{equation} \label{eq:RK} F(0)= \mathscr M_p^{-1}\int_{\R} f(x) |\varphi_p(x)|^{p-2} \varphi_p(x) \dd x, \quad p>0, \end{equation}
holds true for all Schwartz functions in $PW^2$ can be verified by the same argument as in the proof of \cite[Theorem 8.1]{BCOS}, now using the present growth estimates for $\varphi_p$. The constant $c_0\coloneqq \lim_{p\to 0} 2/(p\mathscr M_p)$ whose existence was established in \cite{BCOS}, can be computed with the methods developed here. However, we have refrained from going into the finer details of the asymptotics when $p\to \infty$ or $p\to 0$, including the proof of 
\cite[Conjecture 9.10]{BCOS}. 

Finally, there are a few of the problems from \cite{BCOS} that require different methods. This is the case for \cite[Conjecture 9.3]{BCOS}, which we have verified in the range $p>2$ and for some additional values of $p$. As to the problems concerning $n$-fold convolutions,  we note that the uniqueness in \cite[Conjecture 15 (a)]{BCOS} together with \cite[Conjecture 15 (b)]{BCOS} remains open.

The results of this paper complement \cite{BORS} and show that much of the structure revealed there carries over from $p=1$ to general $p$. The starting point of \cite{BORS} was \eqref{eq:RK}, which becomes particularly manageable when $p=1$ because the ``kernel'' $|\varphi_1|^{-1}\varphi_1$ only takes values $\pm 1$ and changes sign at the zeros of $\varphi_1$. This fact led us to a second order linear differential equation and a functional equation satisfied by the function
\begin{equation} \label{eq:Phi}
\Phi(z)\coloneqq \prod_{n=1}^\infty \left(1+(-1)^n \frac{z}{\tau_n}\right) .
\end{equation}
Interestingly, we now have another characterization of $\varphi_1$ in terms of the first order differential equation \eqref{eq:diffeq} and the conformal map $W_1$. However, there seems to be no simple connection between \eqref{eq:diffeq} and the two characterizations of $\varphi_1$ in terms of $\Phi$. 

We see from Theorem~\ref{thm:analyticity} and Theorem~\ref{thm:radius} a similarity between the cases when $2/p$ is an integer. It would make sense to consider the function $\Phi$ for all such functions, since the reference sequence $\pm (n+\tfrac1p-\frac12)$ is a periodic sequence modulo a finite number of points. Unfortunately, however, we have not been able to find a reasonable counterpart to the theory developed in~\cite{BORS} for $2/p$ an integer larger than $2$. The case $p=1$ still appears singularly unique within the family of Paley--Wiener extremals; the recent papers \cite{FRZ, Littmann, Nguyen-Dang}
reinforce this point.

\subsection*{Outline of the paper}
In the next section, we deduce some elementary estimates for an arbitrary minimizer and prove that its zeros are real and simple for all $p>0$, a result previously known only for $p\ge \tfrac12$ \cite{BCOS}. 
Section~\ref{sec:inputs} establishes the differential equation \eqref{eq:diffeq}, constructs the conformal map \(W_p\), and identifies its image. In Section~\ref{sec:uniqueness}, we use the uniqueness of this image to establish 
Theorem~\ref{thm:uniqueness}, and Section~\ref{sec:monotonicity} proves
Theorem~\ref{thm:monotonicity} using a reflection argument on the image of $W_p$. 
Section~\ref{sec:phase} introduces the
periodic comparison map and an important function, subsequently to be interpreted as the phase of $\varphi_p$; this is the composition of a shifted version of $W_p$ with the inverse of the periodic map. An important point, to be used in the proofs of both Theorem~\ref{thm:analyticity} and
Theorem~\ref{thm:radius}, is that the images of the two conformal maps ``resonate'' exactly when $2/p$ is an integer. Section~\ref{sec:fourier} establishes Theorem~\ref{thm:analyticity} with a proof that also
recovers the Fourier transform formula
of \cite[Theorem~1.3]{BORS} at \(p=1\).
Section~\ref{sec:positivity} proves \eqref{eq:positive-integral}, while 
Section~\ref{sec:zeros} deduces the
zero expansion in Theorem~\ref{thm:radius}. 

\subsection*{AI declaration}
Our starting points were the first-variation identity in \cite{BCOS} and the description of the extremal at \(p=1\) in \cite{BORS}. We used GPT-5.6 Sol and Claude Fable 5 to explore approaches and check calculations. An early clue to the conformal approach came in July 2026, when we used GPT-5.6 Sol 
to study the boundary values of the Cauchy transform between successive positive zeros of \(\varphi_4\). In September, with the help of GPT-6 Astra, we developed the comparison of conformal images that proves uniqueness for \(0<p<1\). The authors have reorganized, substantially simplified, and rewritten any steps that were suggested by LLMs. All mathematical statements and proofs have been independently verified by the authors. The main results of the paper have also been formalized in the Lean~4 proof assistant, using the Mathlib and Tau Ceti libraries, with the help of Claude Code agents (Claude Opus 5.5 and Claude Fable 5.2); the formalization is available at \url{https://github.com/joaquimortega/PaleyWienerExtremals}.
\section{Preliminaries}\label{sec:elementary}

\subsection{Initial growth estimates} We recall from \cite{BCOS} that a minimizer $\varphi_p$ is a real entire function with only real zeros. We will use freely the trivial facts that $|\varphi_p(x)|\le 1$ and $\varphi_p'(0)=0$.

\begin{lemma}\label{u:lem:tail}
Let \(\varphi_p\) be an extremal function for $PW^p$. There exists a constant $C$, depending on $p$ and $\mathscr M_p$, such that 
\begin{equation}\label{u:eq:tail}
 \int_{|x|>R}|\varphi_p(x)|^p\dd x\le\frac C{1+R}\qquad(R\ge0).
\end{equation}
\end{lemma}
\begin{proof}
We first show that there exists $A\ge 2$, depending on $p$ and $\mathscr M_p$, such that \(|\varphi_p(t)|^p\le1/2\) for \(|t|\ge A\). To this end, suppose $\xi$ is a real number such that $|\xi|\ge 2$ and $|\varphi_p(\xi)|^p=\frac12$. Then, since $|\varphi_p'(x)|\le \pi$ by Bernstein's inequality, there is an absolute constant $c$, depending only on $p$ such that
\[ \int_{|\xi-x|\le \frac12}|\varphi_p(x)|^p \dd x \ge c. \]
For $0<\varepsilon < 1$, the $L^p$ integral of $\varphi_p((1-\varepsilon)x)\sinc(\varepsilon x)$ exceeds $\mathscr M_p$ and so
\[ \mathscr M_p \le \frac{1}{1-\varepsilon} \left(\mathscr M_p - c 
+\frac1{\varepsilon^p (|\xi|-\frac12)^p}\right).\]
Assuming $|\xi|$ is so large that we may choose $\varepsilon=(c/2)^{-1/p}(|\xi|-\frac12)^{-1}$, we then get
\[ |\xi|-\frac12 \le (2/c)^{1+1/p}  \mathscr M_p ,\] 
and so
\[ A\le \frac12 + (2/c)^{1/p}\max\left(\frac2c\mathscr M_p, 1\right)
=\frac12 + (2/c)^{1/p+1}\mathscr M_p. \]

We choose again $0<\varepsilon<1$ and note, in a similar way as done above, that
\[ \mathscr M_p \le  \frac{1}{1-\varepsilon}\int_{\mathbb R} |\varphi_p(x)|^p |\varphi_p(ax)|^p \dd x, \qquad a=\frac{\varepsilon}{1-\varepsilon} .  \]
It follows that
\[ \mathscr M_p \le \frac{1}{1-\varepsilon} 
\Bigl(\mathscr M_p- \frac{1}2 \int_{|x|\ge A/a} |\varphi_p(x)|^p \dd x\Bigr),
\]
which implies that
\[ \int_{|x|\ge A/a} |\varphi_p(x)|^p \dd x \le 2\varepsilon \mathscr M_p. \]
Choosing $\varepsilon=A/(A+R)$, we arrive at the desired bound \eqref{u:eq:tail}.
\end{proof}
We already know that $|\varphi_p(x)|^px^2\asymp 1$ away from the zeros $\pm \tau_n$ when $p\ge 1$, and this bound will also be established for $0<p<1$. Hence, a posteriori, the bound in \eqref{u:eq:tail} is optimal for all $p>0$, up to the numerical value of $C$.

The next lemma asserts that the size of a function $PW^p$ as well as that of its derivative depends on a suitable local $L^p$ average.
\begin{lemma}\label{u:lem:local}
Fix $p, N>0$. There is a constant $C$ such that, for every $f$ in $PW^p$, 
\begin{equation}\label{u:eq:peetre}
 |f(x)|^p+|f'(x)|^p
       \le C\int_\R\frac{|f(t)|^p}{(1+|x-t|)^N}\dd t,\qquad x\in\R.
\end{equation}
\end{lemma}
\begin{proof}
Let \(\eta\) be a Schwartz function with
\(\widehat\eta(\xi)=1\) for $\xi$ in \([-\pi,\pi]\), so that
\(f=\eta\ast f\) and $f'=f\ast \eta'$. By H\"{o}lder's inequality, \eqref{u:eq:peetre} follows immediately from these representations when $p\ge 1$. 

The case $0<p<1$ requires more care. To begin with, the representation
\(f=\eta\ast f\) implies that
\begin{equation} \label{eq:point}  |f(x)| \le C\int_\R\frac{|f(t)|^p}{(1+|x-t|)^N} \frac{|f(t)|^{1-p}}{(1+|x-t|)^{\frac{(1-p)}{p}N}}\dd t .\end{equation}
On the one hand, we deduce from \eqref{eq:point} that 
\begin{equation} \label{eq:onone} |f(x)| \le C \sup_{y} \frac{|f(y)|^{1-p}}{(1+|x-y|)^{\frac{(1-p)}{p}N}} \int_\R\frac{|f(t)|^p}{(1+|x-t|)^N} \dd t. \end{equation} On the other hand, using the inequality \(1+|y-t|\le(1+|x-y|)(1+|x-t|)\), we see that \eqref{eq:point} yields 
\[ \frac{|f(x)|}{(1+|x-y|)^{\frac1p N}}
\le C \sup_{z} \frac{|f(z)|^{1-p}}{(1+|z-y|)^{\frac{(1-p)}{p}N}} \int_\R\frac{|f(t)|^p}{(1+|y-t|)^N} \dd t.\]
Taking the supremum with respect to $x$ on the left-hand side, we find that 
\[ \sup_{y} \frac{|f(y)|^p}{(1+|x-y|)^{N}} \le C \int_\R\frac{|f(t)|^p}{(1+|x-t|)^N} \dd t. \]
Inserting this into \eqref{eq:onone}, we obtain the desired bound for $|f(x)|^p$ in terms of the integral in \eqref{u:eq:peetre}. Repeating the above argument with $\eta'$ in place of $\eta$, we get the same bound for $|f'(x)|^p$, and so we arrive at \eqref{u:eq:peetre}.
\end{proof}
Setting $N=2$ in the preceding lemma and invoking Lemma~\ref{u:lem:tail}, we find that
\begin{equation}\label{u:eq:local}
 |\varphi_p(x)|^p+|\varphi_p'(x)|^p
        \le\frac C{1+|x|}.
\end{equation}
A posteriori, this bound is not optimal, but it is good enough for our initial analysis of $\varphi_p$. A useful consequence of \eqref{u:eq:local}
is that, for $|x|\ge 2$, 
\begin{equation}\label{eq:local-holder}
 \bigl| |\varphi_p(x+u)|^p-|\varphi_p(x+v)|^p \bigr|\le\frac{C|u-v|^{\min(p,1)}}{1+|x|},
\qquad |u|, |v|\le 1.\end{equation}
To get from \eqref{u:eq:local} to \eqref{eq:local-holder}, we use the bound $\bigl||a|^p-|b|^p\bigr|\le |a-b|^p$ when $0<p\le 1$ and the mean value theorem when $p>1$, before invoking \eqref{u:eq:local}.
\subsection{Zeros and first variations}

We know from \cite[Lemma 3.2]{BCOS} that all zeros of $\varphi_p$ are real and will now show that they are also simple. We let
\(n_{+}(R)\) be the number of zeros in \(0<x\le R\) and \(n_-(R)\) the number of zeros in \( -R \le x <0\), at the outset counted with multiplicities.

\begin{lemma}\label{u:lem:zeros}
All the zeros of \(\varphi_p\) are real and simple. Moreover, 
\begin{equation} \label{eq:LC} \lim_{R\to \infty} \frac{n_+(R)}{R}=\lim_{R\to \infty} \frac{n_-(R)}{R}=1.\end{equation}
\end{lemma}
\begin{proof}
The limits in \eqref{eq:LC} hold by a classical result going back to Cartwright and Levinson \cite[p. 129]{Levin}. In view of \cite[Theorem 1.4]{BCOS}, we may assume that $0<p<\frac12$. 

We will argue by contradiction. Hence we assume that $\varphi_p$ has a zero of order $m$ at $x=t$. As shown in the proof of \cite[Lemma 3.2]{BCOS}, we may assume that $mp\le 1$. To settle this case, we will make a refinement of an argument found in the proof of \cite[Lemma 3.2]{BCOS}. 

We introduce the function 
	\[\varphi_{p,\varepsilon}(x) := \frac{\big(1-\frac{x}{t-\varepsilon}\big)\big(1-\frac{x}{t+\varepsilon}\big)}{(1-\frac{x}t)^2} \varphi_p(x)\]
	for $0<\varepsilon<\min(1,|t|/2)$. Our plan is to show that 
	\begin{equation} \label{eq:tobep} \|\varphi_{p,\varepsilon}\|_{p}^{p}<\|\varphi_p\|_{p}^{p} \end{equation}
	for sufficiently small  $\varepsilon$, contradicting the assumption that $\varphi_p$ solves the extremal problem. We set $x=t+\xi$ and see that
	\begin{equation} \label{eq:perturb} 
		|\varphi_{p,\varepsilon}(t+\xi)|=\frac{|\xi^2-\varepsilon^2|}{\xi^2|1- \varepsilon^2/t^2|}|\varphi_p(t+\xi)|. 
	\end{equation}
	This implies that
	\[ \int_{|\xi|>1} |\varphi_{p,\varepsilon}(t+\xi)|^{p}\, \dd\xi= \int_{|\xi|>1} |\varphi_p (t+\xi)|^{p}\, \dd\xi+O(\varepsilon^2). \]
	Since $|\varphi_p(t+\xi)|^p=c^p|\xi|^{mp}+O(|\xi|^{mp+1})$ for small $\xi$, we also find that 
	\begin{equation} \label{eq:int1} \int_{|\xi|\le\varepsilon} |\varphi_{p,\varepsilon}(t+\xi)|^{p} \dd \xi
    = c^p \int_{|\xi|\le \varepsilon} (\varepsilon^2-\xi^2)^p |\xi|^{(m-2)p} \dd \xi+O(\varepsilon^{2}) \end{equation} and  
    \begin{equation}\label{eq:int2} \int_{|\xi|\le \varepsilon} |\varphi_p(t+\xi)|^{p}\, \dd \xi=
    c^p \int_{|\xi|\le \varepsilon}  |\xi|^{mp} \dd \xi + O(\varepsilon^2). \end{equation}
	If $mp=1$, then both these integrals are $O(\varepsilon^2)$ while, on the other hand,
	\[\int_{\varepsilon\leq |\xi|\leq 1} |\varphi_{p,\varepsilon}(t+\xi)|^{p}\, \dd \xi= \int_{\varepsilon\leq |\xi|\leq 1} |\varphi_p(t+\xi)|^{p}\, \dd \xi - 2 p c^p \varepsilon^2 \log \frac{1}{\varepsilon}+O(\varepsilon^2) \]
by an application of \eqref{eq:perturb}. Thus \eqref{eq:tobep} holds for sufficiently small $\varepsilon$ .

When \(mp<1\) we make a more careful estimation. 
Using \eqref{eq:perturb} and rescaling \(\xi=\varepsilon v\), we get
\[
 \|\varphi_{p,\varepsilon}\|_p^p-\|\varphi_p\|_p^p
   =c^p\varepsilon^{mp+1}I(m,p)+O(\varepsilon^2),\qquad
 I(m,p)\coloneqq \int_\R\bigl(|v^2-1|^p-|v|^{2p}\bigr)|v|^{(m-2)p}\dd v.
\]
The function  inside the latter integral changes sign at \(|v|=2^{-1/2}\). Thus
\[
 I(m,p)\le2^{-(m-2)p/2}I(2,p).
\]
Since \(0<p<1/2\), the beta integral and the reflection formula give
\[
 I(2,p)=\mathrm B(\tfrac12,1+p)
       -\frac{p}{p+1/2}\mathrm B(\tfrac12-p,p)
       =\mathrm B(\tfrac12,1+p)(1-\sec\pi p)<0,
\]
where $\mathrm B$ denotes the beta function.
\end{proof}

\section{The conformal map \texorpdfstring{$\Psi_p$}{Psi\textunderscore p}}\label{sec:inputs}
\subsection{The differential equation \eqref{eq:diffeq}}

We recall from the introduction that
\begin{equation} \label{eq:Hdef} G_p(z)\coloneqq z\int_\R\frac{x\,|\varphi_p(x)|^p}{x-z}\dd x , \qquad z\in \mathbb H. \end{equation}
We now establish \eqref{eq:diffeq}.
\begin{lemma}\label{u:lem:Cauchy-ode}
For $z$ in $\mathbb H$, we have
\begin{equation} \label{eq:diffeq2}  \frac{G_p'(z)}{G_p(z)}=p \frac{\varphi_p'(z)}{\varphi_p(z)}+\frac{2}{z}-\frac{\mathscr M_p}{G_p(z)}.\end{equation}
\end{lemma}
\begin{proof}
In what follows, we let $\mathcal{Z}(\varphi_p)$ denote the zero set of $\varphi_p$. It is convenient to begin by writing \eqref{eq:Hdef} as
\[ G_p(z)=\mathscr M_p z + z^2 \int_\R\frac{|\varphi_p(x)|^p}{x-z}\dd x,  \]
to improve the convergence of the integral. Then
\begin{equation} \label{eq:Hder} G_p'(z)=2 \frac{G_p(z)}{z}-\mathscr M_p+
z^2 \int_\R\frac{|\varphi_p(x)|^p}{(x-z)^2}\dd x .\end{equation}
Integrating by parts, we find that
\begin{equation}
 \label{eq:intp}   
\int_\R\frac{|\varphi_p(x)|^p}{(x-z)^2}\dd x = p \int_\R\frac{|\varphi_p(x)|^p}{(x-z)} \frac{\varphi_p'(x)}{\varphi_p(x)}\dd x ,\end{equation} 
where
\begin{equation} \label{eq:sump}
    \frac{\varphi_p'(x)}{\varphi_p(x)} =\sum_{t\in \mathcal Z(\varphi)} \left(\frac{1}{x-t}+\frac1t\right). \end{equation} 
By \eqref{u:eq:local}, we have
\[ |\varphi_p(x)|^p \le C\frac{\min(1,\operatorname{dist}^p(x,\mathcal Z(\varphi)))}{1+|x|},\]
and so
\[
 \sum_{t\in\Zset(\varphi)}\int_\R |\varphi_p(x)|^p
  \left|\frac{x}{t(x-t)(x-z)}\right|\dd x \le \sum_{t\in \mathcal Z(\varphi)}\frac{C \log (|t|+2)}{t^2}.
\]
This is finite because $n^{\pm}(R)=O(1+R)$ by Lemma~\ref{u:lem:zeros}. We may therefore insert the sum in \eqref{eq:sump} into the integral on the right-hand side of \eqref{eq:intp} and interchange the integral and the sum. Hence
\[ z^2\int_\R\frac{|\varphi_p(x)|^p}{(x-z)^2}\dd x = p z^2 \sum_{t\in \mathcal{Z}(\varphi)} \int_\R\frac{|\varphi_p(x)|^p}{(x-z)} 
\frac{x}{(x-t)t}\dd x .\]
By \eqref{eq:ortho1}, we may write this as
\[ z^2\int_\R\frac{|\varphi_p(x)|^p}{(x-z)^2}\dd x = p z \sum_{t\in \mathcal{Z}(\varphi)} \int_\R\frac{x|\varphi_p(x)|^p}{(x-z)}\left(\frac{1}{x-t}+\frac1t\right) 
\dd x .\]
Using that
\[\frac1{(x-t)(x-z)}=\frac1{z-t}\Big(\frac1{x-z}-\frac1{x-t}\Big) \]and again invoking \eqref{eq:ortho1}, 
we conclude that
\[ z^2 \int_\R\frac{|\varphi_p(x)|^p}{(x-z)^2}\dd x = p G_p(z) \frac{\varphi_p'(z)}{\varphi_p(z)}.\]
We obtain \eqref{eq:diffeq2} by inserting this into \eqref{eq:Hder}.
\end{proof}

\subsection{Local Cauchy formulas}
We will in what follows use the notation $f(x+i0)\coloneqq \lim_{y\to 0^+}f(x+iy)$.
\begin{lemma}\label{e:cf:local}
Let $\tau$ be a positive zero of $\varphi_p$. Then $G_p(\tau+i0)=0$. More precisely, 
\begin{align}
\label{eq:smallp} G_p(\tau+\eta) & = C_1 i^{1-p} \eta^p +O(|\eta|), \quad 0<p<1; \\
\label{eq:pone}  G_p(\tau+\eta)& = C_2 \eta \log \frac 1{\eta} + O(|\eta|), \quad p=1; \\
\label{eq:largep} G_p(\tau+\eta) & = C_3 \eta + o(|\eta|), \qquad p>1,
 \end{align}
 when $\eta\to 0$ in $\mathbb H$, where $C_1, C_2,C_3$ are positive constants.
\end{lemma}
\begin{proof}
Writing
\[ G_p(\tau+iy)=(\tau+iy) \int_{\R} \frac{x[(x-\tau)+iy]|\varphi_p(x)|^p}{(x-\tau)^2+y^2} \dd x,\]
we see that 
\begin{equation} \label{eq:vert}
\lim_{y\to 0^+} G_p(\tau+iy)=0.
\end{equation}
We may write
\[ G_p(\tau+\eta)=\int_{-r}^r \frac{|t|^p a(t)}{t-\eta} \dd t + R(\eta), \]
where $r$ is so small that $a(t)$ is positive and real analytic on $[-r,r]$ and $R$ is analytic in a neighborhood of $0$. Then 
\[
 \int_{-r}^r\frac{|t|^p a(t)}{t-\eta}\dd t
 =a(\eta)\int_{-r}^r\frac{|t|^p}{t-\eta}\dd t
  +\int_{-r}^r |t|^p\frac{a(t)-a(\eta)}{t-\eta}\dd t ,
\]
where the last integral is analytic in \(\eta\) since the integrand is analytic and uniformly bounded. It remains to deal with 
\[ J_p(\eta)\coloneqq \int_{-r}^r\frac{|t|^p}{t-\eta}\dd t .\]
When $0<p<1$, we set $\eta=iy$ and get
\[
 J_p(iy)=2iy^p\int_0^{r/y}\frac{v^p}{1+v^2}\dd v 
= i^{1-p} (iy)^p \left(A-2\int_{r/y}^\infty \frac{v^p}{1+v^2}\dd v  \right),
\]
where $A=2\int_0^\infty \frac{v^p}{1+v^2} \dd v$. When $y<r$, the product of $y^p$ and the integral to the right can be expanded as an odd power series in $y$. Hence the identity theorem shows that
\[ J_p(\eta)=A\,i^{1-p} \eta^p + O(|\eta|). \] 
Taking into account \eqref{eq:vert}, we arrive at \eqref{eq:smallp}. A direct computation of $J_1(\eta)$ in conjunction with \eqref{eq:vert} yields \eqref{eq:pone}. 

When $p>1$, we let $2k$ be the even integer such that $-1<p-2k \le 1$.
Then, by polynomial division,
\[ J_p(\eta)=P(\eta)+\eta^{2k} \int_{-r}^r\frac{|t|^{p-2k}}{t-\eta}\dd t, \]
where $P$ is a polynomial of degree $2k-1$. The latter integral can be dealt with as in one of the first two cases so that in total 
\[ J_p(\eta)=P(\eta)+o(|\eta|^{2k-1}).\]
Taking into account \eqref{eq:vert}, we arrive at \eqref{eq:largep} with
\[ C_3=\int_{\R} \frac{t^2|\varphi_p(t)|^p}{(t-\tau)^2} \dd t,\]
which is finite because $p>1$.
\end{proof}

\begin{lemma}\label{u:lem:H}
The function \(G_p\)
 continues analytically across a line segment around the origin, with
\(G_p(z)=\mathscr M_pz+O(z^2)\). For every \(\varepsilon>0\) there is a constant
\(C_\varepsilon\) such that
\begin{equation}\label{u:eq:H-growth}
 |G_p(z)|\le C_\varepsilon |z|, \qquad \im z\ge\varepsilon.
\end{equation}
\end{lemma}
\begin{proof}
We write
\begin{equation} \label{eq:Hrep}  G_p(z)=\mathscr M_pz+z^2 \int_\R \frac{|\varphi_p(x)|^p}{x-z}\dd x . \end{equation}
Since $\varphi_p^p$ has an analytic continuation to a neighborhood of the origin, the integral to the right continues analytically across a line segment around the origin. Thus \(G_p(z)=\mathscr M_pz+O(z^2)\).

We deduce from \eqref{eq:Hrep} that
\[ |G_p(z)|\le \mathscr M_p |z| + 2|z| \mathscr M_p + \frac{|z|^2}{\varepsilon} \int_{|x-z|\le |z|/2} |\varphi_p(x)|^p \dd x.\]
By \eqref{u:eq:tail}, which holds for $f=\varphi_p$, we find that 
\[ \int_{|x-z|\le |z|/2} |\varphi_p(x)|^p \dd x \le \int_{|x|\ge |z|/2} |\varphi_p(x)|^p \dd x \le \frac{C}{1+|z|/2}.\]
Now \eqref{u:eq:H-growth} follows with $C_\varepsilon=3\mathscr M_p+4C/\varepsilon$.
\end{proof}

\subsection{The map \(W_p\) and its boundary values}
The differential equation \eqref{eq:diffeq2} can be written as 
\begin{equation} \label{eq:difflog} \frac{\mathscr M_p}{G_p(z)}=\frac{\dd}{\dd z} \log \frac{z^2 \varphi_p^p(z)}{G_p(z)}.\end{equation} By virtue of this relation, we
let \(W_p\) be the primitive of
\(\mathscr M_p/G_p\) on \(\Hp\) normalized by the condition that
\begin{equation}\label{u:eq:W}
 W_p(z)=\log z+O(z),\quad z\to 0,\ z\in\Hp,
\end{equation}
with \(0<\arg z<\pi\), and write \(W_p=U_p+iV_p\). We will see below that the function
\[ \theta_p(x)\coloneqq \arg G_p(x+i0), \quad G_p(x+i0)\coloneqq \lim_{y\to 0^+}G_p(x+iy)\]
plays an essential role in the description of the image of the map $W$. Since 
\[ \im G_p(z)= \int_\R\frac{t^2y}{|t-z|^2}|\varphi_p(t)|^p\dd t>0 , \quad z=x+iy, \]
we may assume that $0<\theta_p(x) < \pi$ when $x$ is neither $0$ nor a zero of $\varphi_p$. 

\begin{lemma}\label{u:lem:W-identity}
The function \(W_p\) is univalent on \(\Hp\) and
\begin{equation}\label{u:eq:power-identity}
 \varphi(z)^p=\frac{G_p(z)}{\mathscr M_pz^2}e^{W_p(z)},\qquad z\in\Hp.
\end{equation}
Both $G_p$ and $W_p$ continue analytically across every interval containing neither $0$ nor a zero of $\varphi_p$. On such an interval, we have 
\begin{equation}\label{u:eq:boundary-mod}
 e^{U_p(x)}=\frac{\mathscr{M}_p}\pi\sin\theta_p(x),\qquad
 V_p'(x)=-\theta_p'(x)<0 .
\end{equation}
\end{lemma}
\begin{proof}
For \(z_1\ne z_2\) in \(\Hp\),
\[
 \frac{W_p(z_2)-W_p(z_1)}{z_2-z_1}
    =\int_0^1 \frac{\mathscr M_p}{G_p(z_1+s(z_2-z_1))}\dd s
\]
has strictly negative imaginary part, so \(W_p\) is univalent.
The identity \eqref{u:eq:power-identity} is immediate from \eqref{eq:difflog} and our normalization of $W_p$. 

The function $x\mapsto x|\varphi_p(x)|^p$ is real analytic on each interval on which it does not vanish. Hence \(G_p\) continues analytically across each such interval, by a deformation of the contour of the Cauchy integral (as in the proof of
Lemma~\ref{e:cf:local}), with \(\im G_p(x+i0)=\pi x^2|\varphi_p(x)|^p>0\). Then $W_p$ continues analytically as well, as it is a primitive of $\mathscr M_p/G_p(z)$. 

Taking absolute values in
\eqref{u:eq:power-identity}, we obtain the formula for \(e^{U_p}\). 
Finally, by the differential equation \eqref{eq:diffeq2}, we obtain the second part of \eqref{u:eq:boundary-mod}:
\[ 0>\im \frac{\mathscr M_p}{G_p(x+i0)}=V_p'(x)=-\im \frac{G'_p(x+i0)}{G_p(x+i0)}=-\theta_p'(x). \qedhere \]
\end{proof}
For every zero $t$ of $x|\varphi_p(x)|^p$, we set
\[ \theta^{\pm}(t)\coloneqq \lim_{x\to t^{\pm}} \arg G_p(x+i0)\quad \text{and} \quad
V^{\pm}(t)\coloneqq \lim_{x\to t^{\pm}} V_p(x). \]
It is clear from Lemma~\ref{u:lem:H} and \eqref{u:eq:W} that
\begin{equation} \label{eq:aroundzero}  \theta^+(0)=V^+(0)=0 \quad \text{and} \quad  \theta^-(0)=V^-(0)=\pi.\end{equation}
The preceding lemma shows that the image of $(0,\tau_1)$ consists of those points $u+iv$ such that
\begin{equation} \label{eq:boundary1} u=\log\frac{\mathscr M_p}{\pi}+\log \sin \theta, \quad v=-\theta, \quad 0 < \theta < \theta^-(\tau_1),\end{equation}
while $(\tau_n,\tau_{n+1})$, $n\ge 1$, consists of those $u+iv$ such that
\begin{equation} \label{eq:boundary2} u=\log\frac{\mathscr M_p}{\pi}+\log \sin \theta, \quad 
v=V^+(\tau_n)+\theta^+(\tau_n)-\theta, \quad 
\theta^+(\tau_n) < \theta < \theta^-(\tau_{n+1}).\end{equation}
We denote the negative zeros of $\varphi_p$ by $\tau_{-n}$, $n\ge 1$, with $0>\tau_{-1}>\tau_{-2}> \cdots $ and set $\tau_0=0$. Then, by symmetry and \eqref{eq:aroundzero}, $V^{\pm}(\tau_{-n})=\pi - V^{\mp}(\tau_{n})$ for $n\ge 0$, and the image under $W_p$ of the interval $(\tau_{-n-1},\tau_{-n})$ is the reflection of the image of $(\tau_{n},\tau_{n+1})$ in the horizontal line $v=\frac{\pi}{2}$. 

In view of these observations, we see that the image of the open intervals between the zeros of $x|\varphi_p(x)|^p$ will be determined once we have identified the numbers
$V^+(\tau_n)$ and $\theta^{\pm}(\tau_n)$ for $n\ge 1$. 

\begin{lemma}\label{lem:thetaV}
When $n\ge 1$,
\[ \theta^{\pm}(\tau_n)=\frac{\pi}{2}(1\mp \min(1,p)), \quad V^{+}(\tau_n)=
- \pi n p - \frac{\pi}{2}(1-\min(1,p)). \]    
\end{lemma}

\begin{proof}
The assertion about $\theta^{\pm}(\tau_n)$ follows directly from Lemma~\ref{e:cf:local}. Taking into account \eqref{u:eq:power-identity}, we see that the formula for $V^+(\tau_n)$ is a consequence of the formula for $\theta^{+}(\tau_n)$
\end{proof}
We see from \eqref{eq:boundary1} and \eqref{eq:boundary2} that the image of each of the intervals between two consecutive zeros of $x^2|\varphi_p(x)|^p$ touches the vertical line $u=\log \frac{\mathscr M_p}{\pi}$. It will be convenient to move this line to the imaginary axis, and so we introduce the shifted map
\[ \Psi_p(z)\coloneqq W_p(z)-\log \frac{\mathscr M_p}{\pi}.\]
To describe the image of $\mathbb H$ under $\Psi_p$, we define
\begin{align*} S_n^+\coloneqq & \{u+iv: \ u\le \log \sin(v+\pi(1+pn)), \ -\pi(1+pn)<v<-\pi pn\}; \\
S_n^-\coloneqq & \{u+iv: \ u\le \log \sin(v-\pi(1+pn)), \ \pi(1+pn)<v<\pi (2+pn)\}.\end{align*}
We then set
\[ \Delta_p \coloneqq \mathbb C \setminus \bigcup_{n\ge 0}(S_n^+\cup S_n^-).\]
Figure~1 depicts $\Delta_p$ for $p=\tfrac12, 1, 2$.

\begin{figure}[tbp]
\centering
\(\Psi_p=W_p-\log(\mathscr M_p/\pi):\Hp\longrightarrow \Delta_p\)
\par\medskip
\hfill

\par\smallskip
\tikz{\fill[mapdomain] (0,0) rectangle (.28,.16);
\node[anchor=west,font=\scriptsize] at (.35,.08) {image domain};
\fill[mapobstacle] (3,0) rectangle (3.28,.16);
\node[anchor=west,font=\scriptsize] at (3.35,.08) {complement of $\Delta_p$};}
\caption{The domain \(\Delta_p=\Psi_p(\Hp)\)}
\label{fig:conformal-domains}
\end{figure}

We may finally state the main theorem concerning the conformal map $\Psi_p$. 
\begin{theorem}\label{e:cf:onto}
The function \(\Psi_p\) maps \(\Hp\) conformally onto \(\Delta_p\). 
\end{theorem}
The preceding discussion shows that $\Psi_p$ maps $\mathbb H$ into $\Delta_p$. It also verifies that every point $x$ on the real line that is not a zero of $x \varphi_p(x)$, is mapped to a finite point of $\partial \Delta_p$. Theorem~\ref{e:cf:onto} is therefore a consequence of the following lemma.
\begin{lemma}
\label{lem:boundary-surjectivity}
Let \(D\subsetneq\C\) be a simply connected domain and let
\(F:\Hp\to D\) be univalent. Suppose that for almost every \(x\) in \(\R\),
\(F(z)\) tends to a finite point of \(\partial D\) as \(z\to x\) in
\(\Hp\). Then \(F(\Hp)=D\).
\end{lemma}
\begin{proof}
Let \(\mathbb D\) be the unit disc. We pick conformal maps
\(T:\mathbb D\to\Hp\) and \(R:D\to\mathbb D\) so that
\(f=R\circ F\circ T\) satisfies \(f(0)=0\). When $z$ approaches a finite point of \(\partial D\), \(|R(z)|\to1\), since the inverse image under
\(R\) of every compact subset of \(\mathbb D\) is compact in \(D\).
Thus \(|f(re^{i\theta})|\to 1\) for almost every \(\theta\), and so $f$  is an inner function. Since $f(0)=0$, we may write
\(f(z)=\sum_{n\ge 1}a_nz^n\) and have thus
\[
 \sum_{n\ge1}|a_n|^2=1 . \]
On the other hand, univalence and the area
formula give 
\[
 \sum_{n\ge1}n|a_n|^2
       =\frac{\operatorname{area}(f(\mathbb D))}{\pi}\le1.
\]
Hence \(a_n=0\) for \(n\ge2\) and \(|a_1|=1\). We conclude that the map \(f\) is a
rotation, and so \(F\) is onto.
\end{proof}

\section{Uniqueness of \texorpdfstring{$\varphi_p$}{varphi\textunderscore p} in the range \texorpdfstring{$0<p<1$}{0 < p < 1}}\label{sec:uniqueness}

\begin{proof}[Proof of Theorem~\ref{thm:uniqueness} for \(0<p<1\)]
We let \(\varphi_p\) be a minimizer in $PW^p$ and construct $G_p$ and $W_p$ as above. We assume that there exists another minimizer \(\tilde{\varphi}_p\) in $PW^p$ and construct its associated Cauchy transform $\tilde{G}_p$ and conformal map $\tilde{W}_p$. It suffices to show that $W_p=\tilde{W}_p$. Indeed, the $L^p$ integrals of $\varphi_p$ and $\tilde{\varphi}_p$ are the
same number \(\mathscr M_p\). Hence if $W_p=\tilde{W}_p$, then $G_p=\tilde{G}_p$ by construction, and so $\varphi_p=\tilde{\varphi}_p$ by  
\eqref{u:eq:power-identity}.

We define $T\coloneqq W_p^{-1}\tilde{W}_p$. Since the image of $W_p$ equals that of $\tilde{W}_p$, $T$ is a self-map of $\mathbb H$. We see that $T$ fixes $\infty$ because $W_p(x)\to \infty$ when $x\to \infty$, whence $T(z)=az+b$ with $a>0$ and $b$ real. But both $W_p(z)$ and $\tilde{W}_p(z)$ are $\log z+O(z)$ when $z\to 0$, and so the relation $W_pT=\tilde{W}_p$ implies $b=0$ and $a=1$. 
\end{proof}

From now on, \(\varphi_p\) denotes the unique minimizer,
\(0<p<\infty\), and \(0<\tau_1<\tau_2<\cdots\) its positive zeros. Since $\varphi_p$ is an even function, the
canonical product of Lemma~\ref{u:lem:zeros} becomes
\begin{equation}\label{eq:paired-product}
 \varphi(z)=\prod_{n\ge1}\left(1-\frac{z^2}{\tau_n^2}\right).
\end{equation}
Moreover, since \(\varphi(0)=1\), we get from \eqref{eq:Hrep} and the definition of $\Psi_p$ that 
\begin{equation}\label{eq:origin-symmetry}
 G_p(z)=\mathscr M_p z+i\pi z^2+O(z^3),\quad
 G_p(-\bar z)=-\overline{G_p(z)},\quad
 \Psi_p(-\bar z)=\overline{\Psi_p(z)}+i\pi .
\end{equation}
Indeed, by \eqref{u:eq:power-identity} and the formula $\Psi_p=W_p-\log (\mathscr M_p/\pi)$, 
\begin{equation}\label{eq:L-formula}
 \Psi_p(z)=\log\pi+2\log z+p\log\varphi_p(z)-\log G_p(z),
\end{equation}
where we use the branch of $\log \varphi_p$ in $\mathbb H$ such that \(\log\varphi_p (0)=0\) and the arguments of \(z\) and \(G_p\) lie in \((0,\pi)\).
A further consequence of \eqref{eq:paired-product} is that the function \(\log\varphi_p\) is positive on the positive imaginary axis and so
\begin{equation}\label{eq:L-axis}
 \im \Psi_p(iy)=\frac\pi2,\qquad y>0. 
\end{equation}
Thus \(\Psi_p\) maps the first quadrant onto
\(\Delta_p\cap\{u+iv: \ v<\pi/2\}\). 

\section{Strict monotonicity of \texorpdfstring{$p\mathscr M_p$}{pM\textunderscore p}}\label{sec:monotonicity}
\subsection{The derivative of \(p\mapsto \mathscr{M}_p\)}
\begin{lemma}\label{e:env:derivative}
The function \(p\mapsto \mathscr M_p\) belongs to \(C^1((0,\infty))\), and
\begin{equation}\label{e:eq:mass-derivative}
 \frac{\dd}{\dd p}\mathscr M_p=\int_\R|\varphi_p(x)|^p\log|\varphi_p(x)|\dd x .
\end{equation}
\end{lemma}
\begin{proof}
Since $\varphi_p$ and $\varphi_q$ are extremal functions, we have
\begin{equation}\label{e:env:sandwich}
 \int_\R(|\varphi_q(x)|^q-|\varphi_q(x)|^p)\dd x
 \le \mathscr M_q-\mathscr M_p
 \le\int_\R(|\varphi_p(x)|^q-|\varphi_p|^p(x))\dd x .
\end{equation}
For \(0<s\le1\), 
\[\frac{s^q-s^p}{q-p}=\int_0^1s^{p+t(q-p)}\log s\dd t. \] Hence, if
\(q>p\), then Fubini's theorem turns \eqref{e:env:sandwich} into
\[
 \int_0^1\!\!\int_\R |\varphi_q(x)|^{p+t(q-p)}\log|\varphi_q(x)|\dd x\dd t
 \le \frac{\mathscr M_q-\mathscr M_p}{q-p}\le
 \int_0^1\!\!\int_\R |\varphi_p(x)|^{p+t(q-p)}\log|\varphi_p(x)|\dd x\dd t,
\]
and the inequalities are reversed if \(q<p\). It is clear that the integral to the right will tend to the integral on the right-hand side of \eqref{e:eq:mass-derivative}. Taking into account that $|\varphi_q|\le 1$, we thus see that we are done if we can show that
\begin{equation} \label{eq:left} \lim_{q\to p} \int_{\R} |\varphi_q(x)|^{p}\log|\varphi_q(x)|\dd x= 
\int_\R|\varphi_p(x)|^p\log|\varphi_p(x)|\dd x. \end{equation}
The function $\varphi_p$ belongs to $L^q$ for any $q>p/2$. For $q>p$, this follows from the bound $|\varphi_p|\le 1$. For $p/2<q<p$, we use Lemma~\ref{u:lem:tail}  and H\"older’s inequality on $R<|x|<2R$ to get:
\[
\int_{R\le |x|\le 2R} |\varphi_p|^q \le (2R)^{1-q/p}\left(\int_{R\le|x|\le 2R}|\varphi_p|^p\right)^{q/p}\lesssim R^{1-2q/p}.
\]
Summing over $R=2^k$, we see that $\varphi_p$ is in $L^q$. 
By the bound $|\varphi_q(z)|\le e^{\pi|\im z|}$, the functions $\varphi_q$  constitute a normal family.
Since $\|\varphi_q\|_q\le \|\varphi_p\|_q$, we find that 
$\limsup_{q\to p}\mathscr M_q\le \mathscr M_p$. Fatou's lemma applied to any locally uniformly convergent subsequence gives the reverse inequality $\mathscr M_p \le \liminf_{q\to p}\mathscr M_q$ and shows that its limit is a minimizer at $p$ and thus equals $\varphi_p$. Thus $\mathscr M_q\to \mathscr M_p$ and $\varphi_q\to\varphi_p$ uniformly over compact sets. That, in conjunction with Lemma~\ref{u:eq:peetre}, yields \eqref{eq:left}.
\end{proof}

\subsection{A Poisson integral}
We are interested in the function
\[ F(z)\coloneqq \frac{G_p(z)}{z^2} \log \varphi_p(z), \qquad z\in \mathbb H. \]
Since $G_p(z)=\mathscr M_p z+O(z^2)$ and $\log \varphi_p(z)=O(z^2)$ when $z\to 0$, $F$ continues analytically across a line segment around $0$. By Theorem~\ref{thm:radius}, $|\im G_p(x+i0)|\le C$. It follows that $G_p(x+i0)$ is a function of bounded mean oscillation \cite[Chapter VI]{Garnett}. Since we also have $|\log \varphi_p(z) | \le C|z|$ away from the zeros, this implies that $F$ is in the Hardy space $H^2$
of the upper half-plane. It then follows that
\begin{equation} \label{eq:Poisson} F(z) = \frac{\im z}{\pi} \int_{\R} F(t+i0) \frac{\dd t}{|z-t|^2} , \qquad z\in \mathbb H .\end{equation}
Setting $z=iR$ in \eqref{eq:Poisson} and taking into account that $\im F(x+i0)$ is an even function, we get 
\begin{equation}\label{e:eq:regularized}
 2\int_0^\infty n_+(x)
        \frac{\re G_p(x+i0)}{x^2} \frac{R^2\dd x}{(x^2+R^2)}
  =\int_\R|\varphi_p(x)|^p\log|\varphi_p(x)|\frac{R^2\dd x}{x^2+R^2}
       - R \im F(iR).
\end{equation}
Our next lemma shows that $\lim_{R\to \infty} R\im F(iR)=-\mathscr M_p/p$, since $\log \varphi(iR)/R\to \pi$.
\begin{lemma}\label{e:lem:correction}
We have \(\im G_p(iy)\to \mathscr M_p/(p\pi)\)  as
\(y\to\infty\).
\end{lemma}
\begin{proof}
We note that
\[ \re G_p'(iy)=-\frac{\dd}{\dd y}\im G_p(iy)\to 0\]
when $y\to \infty$, because 
\[ \im G_p(iy)=y\int_{\R} \frac{t^2|\varphi_p(t)|^p}{t^2+y^2} \dd t .\]
Hence, by the differential equation \eqref{eq:diffeq},
\[ \lim_{y\to \infty} \im{G_p(iy)}=\frac{\mathscr M_p}{p \lim_{y\to \infty} \frac{\dd}{\dd y} \log\varphi(iy)}. \]
Here $\lim_{y\to \infty} \frac{\dd}{\dd y} \log\varphi(iy)=\pi$ by the following argument. The function $\pi \im z-\log |\varphi_p(z)|$ is a nonnegative harmonic function on $\mathbb H$, so there is a nonnegative measure $\mu$ on $\R$ and a nonnegative constant $c$ such that
\[ \pi \im z - \log |\varphi (z)| = c \im z+\frac{\im z}{\pi} \int_{\R}
\frac{\dd \mu(t)}{|z-t|^2}.\]
Since the type of $\varphi_p$ is $\pi$, we must have $c=0$. Restricting to 
$z=iy$ and differentiating with respect to $y$, we get the desired limit 
because 
\[ \frac{\dd}{\dd y}\frac{y}{\pi} \int_{\R}
\frac{\dd \mu(t)}{t^2+y^2} \to 0\]
by Lebesgue's dominated convergence theorem.
\end{proof}
Now applying Lebesgue's dominated convergence theorem to the integral on the right-hand side of \eqref{e:eq:regularized}, we get
\begin{equation}\label{e:eq:bridge}
 \lim_{R\to\infty}2\int_0^\infty n_+(x)
 \frac{\re G_p(x+i0)}{x^2} \frac{R^2\dd x}{(x^2+R^2)}
       =\int_\R |\varphi_p(x)|^p\log|\varphi_p(x)|\dd x+\frac{\mathscr M_p}p .
\end{equation}

\subsection{A reflection argument on \(\Delta_p\)}
It remains to show that the limit on the left-hand side of \eqref{e:eq:bridge} is positive.
We begin by noting that 
\[ \frac{\re G_p(x+i0)}{x^2}=\pi\cot \theta(x) |\varphi_p(x)|^p. \]
We now make the change of variable $\theta=\theta(x)$ in each interval $(\tau_n,\tau_{n+1})$ which, by  Lemma~\ref{lem:thetaV}, then becomes symmetric about \(\frac{\pi}{2}\). We let $x_n(\theta)$ be the corresponding inverse function, with $\frac{\pi}{2}(1-\min(1,p))<
\theta <\frac{\pi}{2}(1+\min(1,p))$. We find that
\[ \dd \theta = \theta'(x) \dd x = - \im \frac{\mathscr M_p}{G_p(x+i0) } \dd x , \qquad \]
and so
\[ \frac{\re G_p(x+i0)}{x^2} \dd x = \cot \theta \frac{|G_p(x_n(\theta)+i0)|^2}{\mathscr M_p x_n^2(\theta)} \dd \theta .\]
Since $x\mapsto (x^2+R^2)^{-1}$ is a decreasing function, we obtain the inequality in \eqref{eq:monotonicity} from the following lemma.
\begin{lemma}
For every $n\ge 1$ and $0<\xi < \frac{\pi}{2}\min(1,p)$, 
\begin{equation} \label{eq:keyin} \frac{|G_p(x_n(\frac{\pi}{2}-\xi)+i0)|}{x_n(\frac{\pi}{2}-\xi)}>\frac{|G_p(x_n(\frac{\pi}{2}+\xi)+i0)|}{x_n(\frac{\pi}{2}+\xi)}.\end{equation}
\end{lemma}
\begin{proof}
The chain rule shows that 
\[ \frac{\dd}{\dd w}\log \Psi_p^{-1}(w)=\frac{1}{\Psi_p'(\Psi_p^{-1}(w))\Psi_p^{-1}(w)}
=\frac{G_p(\Psi_p^{-1}(w))}{\mathscr M_p \Psi_p^{-1}(w)}.\]
Thus we see that \eqref{eq:keyin} is equivalent to the assertion that if $u+iv_+$ and $u+iv_-$ are two points on $\partial S_n^+\cap \Delta_p$ with $v_+>v_-$, then
\begin{equation} \label{eq:keymap}\Big|\frac{\dd}{\dd w}\log \Psi_p^{-1}(u+iv_+)\Big|>\Big|\frac{\dd}{\dd w}\log \Psi_p^{-1}(u+iv_-)\Big|.\end{equation}
To prove this bound, we will analyze the harmonic function 
\[ Q(w)\coloneqq \frac{1}{\pi}\im\log\Psi_p^{-1}(w)=\frac1\pi\arg\Psi_p^{-1}(w) ,\]
which satisfies $0<Q(w)<1$ in $\Delta_p$, $Q(w)=0$ if $w$ is a finite
point in $\partial \Delta_p\cap (\mathbb C \setminus \mathbb H)$ and $Q(w)=1$
if $w$ is a finite point in $\partial \Delta_p\cap\mathbb H$. We will symmetrize $Q$ in the following way. Set $\chi_n\coloneqq -\frac{\pi}2-\pi pn$ and let 
$R_n$ denote reflection in the horizontal line $v=\chi_n$. Define the domain
\[ \Omega_n \coloneqq \Delta_p\cap R_n \Delta_p\cap \{u+iv: \ v<\chi_n\},\]
and set 
\[ J(w)\coloneqq Q(R_n(w))-Q(w).\]

\begin{figure}[tbp]
\centering
\begin{tikzpicture}[x=1.35cm,y=1.05cm,font=\scriptsize,>=Stealth]
\begin{scope}
\clip (-2.65,-5.25) rectangle (2.55,.95);
\fill[mapdomain] (-2.65,-5.25) rectangle (2.55,0);
\foreach \c in {-6,-4.5,-3,-1.5,0,1.5,3.5,5} {
  \fill[mapobstacle]
    (-2.8,{\c-.499}) --
    plot[domain=-.499:.499,samples=101,variable=\t]
      ({ln(cos(180*\t))},{\c+\t}) -- (-2.8,{\c+.499}) -- cycle;
}
\foreach \c in {-5,-3.5,-1.5,0,1.5,3,4.5,6} {
  \fill[mapadded]
    (-2.8,{\c-.499}) --
    plot[domain=-.499:.499,samples=101,variable=\t]
      ({ln(cos(180*\t))},{\c+\t}) -- (-2.8,{\c+.499}) -- cycle;
}
\foreach \c in {-6,-4.5,-3,-1.5,0,1.5,3.5,5} {
  \draw[mapblue,line width=.8pt]
    plot[domain=-.499:.499,samples=101,variable=\t]
      ({ln(cos(180*\t))},{\c+\t});
}
\foreach \c in {-5,-3.5,-1.5,0,1.5,3,4.5,6} {
  \draw[maporange,densely dashed,line width=.8pt]
    plot[domain=-.499:.499,samples=101,variable=\t]
      ({ln(cos(180*\t))},{\c+\t});
}
\end{scope}
\draw[dash dot,black!65] (-2.65,0)--(2.55,0)
  node[right] {$v=\chi_n$};
\draw[->,black!50] (0,-5.3)--(0,1.1) node[above] {$v$};
\draw[->,black!50] (.1,.8)--(2.55,.8) node[right] {$u$};
\node[anchor=north west] at (.08,-.04) {$\chi_n$};
\node[font=\large,text=mapblue] at (1.35,-2.3) {$\Omega_n$};
\draw[<->,black!65] (1.1,-.6)--(1.1,.6);
\fill (1.1,-.6) circle (1.4pt) node[right] {$w$};
\fill (1.1,.6) circle (1.4pt) node[right] {$R_n(w)$};
\node[anchor=east] at (-.45,-.22) {$S_n^+$};
\node at (1.25,-5.02) {$\vdots$};
\node[anchor=south] at (-1.15,1.05) {$p=\tfrac32,\quad n=1$};
\end{tikzpicture}
\par\smallskip
\begin{tikzpicture}[font=\scriptsize]
\draw[mapblue,line width=.8pt] (0,0)--(.55,0);
\node[anchor=west] at (.65,0) {$\partial \Delta_p$};
\draw[maporange,densely dashed,line width=.8pt] (2.5,0)--(3.05,0);
\node[anchor=west] at (3.15,0) {$\partial(R_n\Delta_p)$};
\fill[mapdomain] (6, -.08) rectangle (6.35,.08);
\node[anchor=west] at (6.45,0) {$\Omega_n$};
\end{tikzpicture}
\caption{The reflection domain
$\Omega_n=\Delta_p\cap R_n\Delta_p\cap\{v<\chi_n\}$
(blue shading), shown for $p=\tfrac32$, $n=1$, so $\chi_n=-2\pi$.
Grey and orange regions are excluded by $\Delta_p$ and
$R_n\Delta_p$, respectively; where they overlap, orange is shown.
The two boundaries coincide near $\partial S_n^+$.
Reflection pairs $w$ with $R_n(w)$ across $v=\chi_n$, where $J=0$.
}
\label{fig:omega-reflection}
\end{figure}
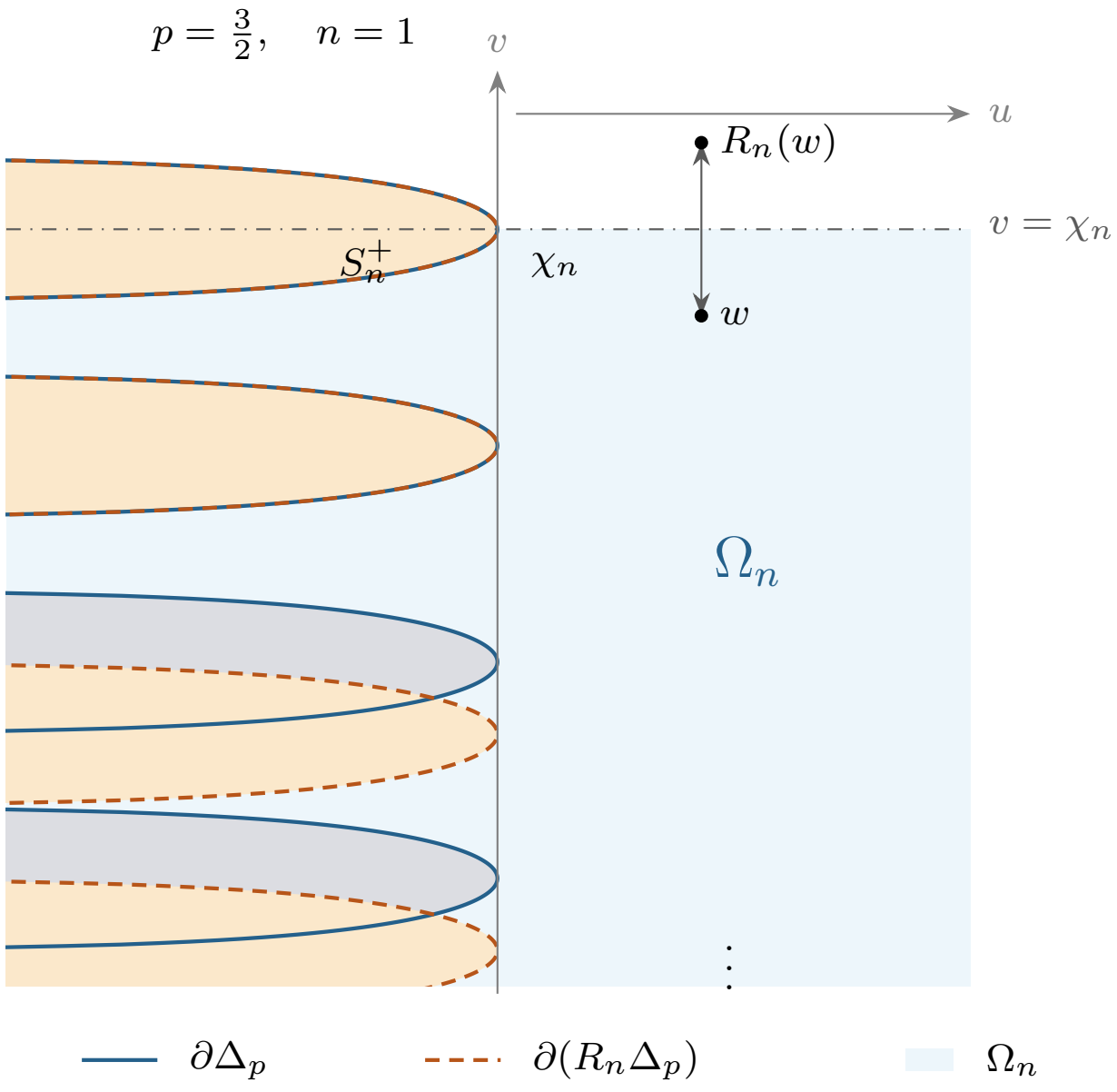

We note that $J(w)=0$ if $w=u+i\chi_n$. Moreover, if $w$ is in $\partial \Omega_n \cap \partial \Delta_p$, then $J(w)\ge 0$ since $Q(w)=0$. If $w=u+iv$ is in $\partial\Omega_n\cap\partial(R_n\Delta_p)$ with $v\ge2\chi_n$, then $R_n(w)$ is in $S_m^+$ for some $m\ge0$, so $w$ is in $R_nS_m^+=S_{2n-m}^+$; for $m\le2n$ this is one of the sets removed to form $\Delta_p$, and for $m>2n$ its part below $v=-\frac\pi2$ lies in $S_0^+$. Either way, $w$ is not in $\Delta_p$, so $w$ is in $\partial\Delta_p$ and $J(w)=0$. On the other hand, if $w=u+iv$ is in $\partial \Omega_n$ with $v< 2\chi_n$ and $w$ is in $\partial R_n \Delta_p$, then $J(w)\ge 0$ since $Q(R_n(w))=1$. Hence $J(w)\ge 0$ on $\partial \Omega_n$. 

 We see that $0<J(w)<1$ for $w$ in $\Omega_n$. Indeed, if $\Lambda$ is a conformal map from the unit disc to $\Omega_n$, we may write $J(\Lambda(z))$ as a Poisson integral of a nontrivial function taking values in $[0,1]$. Since $J(w)=0$ for $w$ in $\partial S_n\cap \partial \Omega_n$, Hopf's lemma shows that for such a $w$, the directional derivative of $J$ in the direction of the inward pointing normal is strictly positive. But this means that the directional derivative of $Q(R_n(w))$ is strictly larger than that of $Q(w)$, i.e. the normal derivative of $Q$ at the reflected point $u+iv_+$ is the larger one. Since both $Q(w)$ and $Q(R_n(w))$ are constant on $\partial S_n\cap \partial \Omega_n$, the last assertion implies \eqref{eq:keymap}.
 \end{proof}

\section{The periodic comparison map \texorpdfstring{$\Upsilon_p$}{Upsilon\textunderscore p} and the composition \texorpdfstring{$\Upsilon^{-1}_p\Psi_p$}{Upsilon\textasciicircum(-1)\textunderscore p Psi\textunderscore p}}\label{sec:phase}

\subsection{The periodic comparison map \(\Upsilon_p\)}
We recall from the introduction that the periodic counterpart to $G_p$ is the function
\[ H_p(z)\coloneqq z\int_\R\frac{|\sin\pi x|^p}{x(x-z)}\dd x
= \int_\R\frac{|\sin\pi x|^p}{x-z}\dd x.
\]
We may now build a conformal map in exactly the same way as was done 
in Section~\ref{sec:inputs}. To begin with, we have the following differential equation. 
\begin{lemma}\label{lem:diffper}
For $z$ in $\mathbb H$, we have
\begin{equation} \label{eq:diffeqper}  \frac{H_p'(z)}{H_p(z)}=p \pi \cot(\pi z)-\frac{p\ell_p}{H_p(z)}, \qquad  \ell_p\coloneqq \pi^2 \int_0^1 \sin^p \pi t \dd t. \end{equation}
\end{lemma}
\begin{proof}
The proof is technically simpler in this case because we may write, by periodicity,
\[ H_p(z)=\pi \int_0^1 \sin^p(\pi x) \cot(\pi(x-z)) \dd x. \] 
Hence, differentiating and integrating by parts, we find that
\[ H_p'(z)=p \pi^2 \int_0^1 \sin^{p-1}(\pi x)\cos (\pi x) \cot(\pi(x-z)) \dd x.\]
Using the identity 
\[ \cos t \cot (t-s)=\cot s \sin t \cot (t-s)-\cos(t-s)/\sin s, \]
we then get
\[ H_p'(z)=
p\pi \cot(\pi z) H_p(z) - \frac{p\pi^2}{\sin \pi z} \int_0^1 \sin^{p-1}(\pi x)\cos(\pi(x-z)) \dd x .\]
Writing $\cos(\pi(x-z))=\cos(\pi x)\cos(\pi z)+\sin(\pi x)\sin(\pi z)$ in the latter integral, we obtain \eqref{eq:diffeqper}.
\end{proof}
Therefore, the conformal map in the periodic case becomes
\begin{equation}\label{p:eq:periodic}
 \Upsilon_p (z) \coloneqq \log\pi+p\log\sin(\pi z)-\log H_p(z).
\end{equation}
We will write $\Upsilon_p=\mathcal U + i \mathcal V$ and let $\vartheta (x)$ be the argument of $H_p(x+i0)$. The counterpart to Lemma~\ref{u:lem:W-identity} reads as follows
\begin{lemma}\label{lem:mapper}
The function \(\Upsilon_p\) is univalent on \(\Hp\) and
\begin{equation}\label{eq:peridentity}
 \sin^p(\pi z)=\frac{H_p(z)}{\pi}e^{\Upsilon_p(z)},\qquad z\in\Hp.
\end{equation}
Both $H_p$ and $\Upsilon_p$ continue analytically across every interval containing no integer. On such an interval, we have 
\begin{equation}\label{eq:perinter}
 e^{\mathcal U(x)}=\sin\vartheta(x),\qquad
 \mathcal V'(x)=-\vartheta'(x)<0 .
\end{equation}
\end{lemma}
\begin{proof}
Univalence is established as in the proof of Lemma~\ref{u:lem:W-identity}. The identity \eqref{eq:peridentity} is immediate from \eqref{eq:diffeqper} and our normalization of $\Upsilon_p$. 

The function $x\mapsto |\sin (\pi x)|^p$ is real analytic on each interval on which it does not vanish. Hence \(H_p\) continues analytically across each such interval by the same contour deformation, with \(\im H_p(x+i0)=\pi |\sin \pi (x)|^p>0\). Then $\Upsilon_p$ continues analytically as well, as it is a primitive of $p\ell_p/H_p(z)$. 

Taking absolute values in
\eqref{eq:peridentity}, we obtain the formula for \(e^{\mathcal U}\). 
Finally, by the differential equation \eqref{eq:diffeqper}, we obtain the second part of \eqref{eq:perinter}:
\[ 0>\im \frac{p\ell_p}{H_p(x+i0)}=\mathcal V'(x)=-\im \frac{H_p'(x+i0)}{H_p(x+i0)}=-\vartheta'(x). \qedhere \]
\end{proof}
The remaining part of the analysis is completely analogous to that in the nonperiodic case. In particular, the interval $(n,n+1)$ on the real line is mapped to 
\[ u=\log \sin \theta, \quad v=-pn\pi-\theta , \quad \frac{\pi}{2}(1-\min(1,p))<\theta<\frac{\pi}{2}(1+\min(1,p)).\]
The image of $\mathbb H$ under $\Upsilon_p$ is now just
\[  \Sigma_p  \coloneqq \mathbb C \setminus \bigcup_{n\in \mathbb Z}S_n^+.\]
An important observation is that $\Sigma_p$ is a subset of $\Delta_p$ if and only if $2/p$ is a positive integer.

\subsection{A distortion of the identity map} We now introduce the function
\[ \varrho_p(z)\coloneqq \Upsilon_p^{-1}(\Psi_p(z)), \]
where the domain $\Omega_p$ of $\varrho_p$ consists of those $z$ in $\mathbb H$ such that $\Psi_p(z)$ is in $\Sigma_p$. The function $\varrho_2$ is the identity map. For general $p$, the deviation of $\varrho_p$ from the identity map embodies important information about $\varphi_p$. Note that $\varrho_p$ is well defined for $z$ in the first quadrant when $p\ge 3/2$. For general $p$, we will use the following result.
\begin{lemma} Let $a_p$ be the real number such that $\Psi_p(a_p)=-i\tfrac{\pi}{2}$. Then there is an open set $\Omega_+$ such that 
\[ \{z=x+iy: \ x\ge 0, y>0, |z|>a_p\} \subset \Omega_+\subset \Omega_p . \]\end{lemma}
\begin{proof}
We begin by locating the image of the segment $[-i\tfrac{\pi}{2},i\tfrac{\pi}2]$ under $\Psi_p^{-1}$. This curve, which we will call $\gamma$, can be represented as
\[ z(t)\coloneqq \Psi_p^{-1}(it)=a_p+\frac{i}{\mathscr M_p}\int_{-\frac{\pi}{2}}^t G_p(\Psi_p^{-1}(is)) \dd s, \quad t\in [-\tfrac{\pi}{2},\tfrac{\pi}{2}]. \]
Since $z(\tfrac{\pi}2)$ lies on the imaginary axis and $\im G_p(z)>0$, $\gamma$ lies in the strip $0\le x\le a_p$. 
We write
\[ G_p(z)=z \int_{\R}\frac{t^2|\varphi_p(t)|^p}{|t-z|^2} \dd t - |z|^2 \int_{\R}\frac{t|\varphi_p(t)|^p}{|t-z|^2} \dd t \]
and observe that the latter term is negative when $\re z>0$ because $\varphi_p$ is an even function. Thus $\re G_p(z) < \frac{\re z}{\im z}\im G_p(z)$, and so $\gamma$ must lie under the circular arc $|z|=a_p$. We finish the proof by observing  that $\Psi_p^{-1}((0,\infty))$ lies in $\Omega_p$. 
\end{proof}
To get a useful representation for $\varrho_p$, we will now use Schwarz reflection in two steps. First, we observe that $\varrho_p$ is real on the real line and extends analytically across $x\ge a_p$. Hence we get an analytic continuation of $\varrho_p$ to the set 
\[ \{z=x+iy: \ x\ge 0, |z|>a_p\}. \] 
by the rule $\varrho_p(\overline{z})=\overline{\varrho_p(z)}$. To get a further extension to the left half-plane, we establish the following lemma. 
\begin{lemma}\label{lem:distort}
    For every $\varepsilon>0$,
    \[ \varrho_p(iy)=\frac12-\frac1p+O(e^{-(2-\varepsilon)\pi |y|})+i(y+o(|y|)) ,\]
where the terms $O(e^{-(2-\varepsilon)\pi|y|})$ and $o(|y|)$ are both real.
\end{lemma}
\begin{proof} 
By the definition of $\Psi_p$ and Lemma~\ref{e:lem:correction}, we have 
\[ \Psi_p(iy)= i\frac{\pi}{2}+p\pi y + o(y),\]
where the term $o(y)$ is real. On the other hand, 
\[ \Upsilon_p(x+iy)= \kappa_p i \frac{\pi}{2}\big(p(1-2x)-1\big)+p\pi y+O(e^{-2\pi y}), \quad \kappa_p\coloneqq \log\frac{\pi^2}{2^p\ell_p}, \]
uniformly in $x$, since $\cot(\pi(t-x-iy))=i+O(e^{-2\pi y})$. Since $\varrho_p(iy)=\xi+i\eta $ means that $\Upsilon_p(\xi+i\eta)=\Psi_p(iy)$, the desired result follows by combining the asymptotic expression for $\Psi_p(iy)$ with that of $\Upsilon_p(\xi+i\eta)$ (the real constant $\kappa_p$ only shifts $\eta$ by $O(1)$). 
\end{proof}
Now set $\omega(t)\coloneqq \re \varrho_p(it)-\frac12+\frac{1}p$ for $|t|>a_p$, which is an even function because $\varrho_p(\bar z)=\overline{\varrho_p(z)}$). Then
\[ K(z)\coloneqq \frac{1}{\pi} \int_{|t|>a_p} \frac{\omega(t)}{z-it} \dd t\]
is analytic in the right half-plane. Moreover, since $\omega$ is a smooth function on $|t|>a_p$, $K$ extends to a continuous function on $\{\re z>0\}\cup\{z=iy:|y|>a_p\}$, with $\re K(iy)=\omega(y)$ for $|y|>a_p$. We see that $\re (\varrho_p(iy)-\tfrac12+\tfrac1p-K(i y))=0$ for $|y|>a_p$, and so $\varrho_p(z)-z-\tfrac12+\tfrac1p-K(z)$ extends to an analytic function in $|z|>a_p$ by Schwarz reflection in the imaginary axis. Hence we may write 
\begin{equation} \label{eq:repr} \varrho_p(z)= z +\tfrac12-\tfrac1p+K(z)+R(z),\end{equation}
where $R(z)$ extends to an analytic function in the domain $|z|>a_p$. Note that, by our initial observation, $R\equiv 0$ when $p\ge 3/2$. On the other hand, when $2/p$ is an integer, $K\equiv 0$. 

We now prove that $R(z)=o(|z|)$ when $z\to \infty$. By symmetry, it suffices to obtain this bound in the first quadrant. We have plainly $K(z)=O(1/|z|)$ so, taking into account Lemma~\ref{lem:distort}, we only need to check that $\varrho_p(z)=O(|z|)$ in the first quadrant. The proof of Lemma~\ref{lem:distort} shows that $\varrho_p$ maps the half-plane $\re z>a_p$ into another half-plane. Then representing $\varrho_p$ in terms of a Herglotz integral in $\re z >a_p$ and estimating $\varrho_p$ as in the proof of Lemma~\ref{lem:distort} in the strip $0<\re z < 2a_p$, we arrive at the desired bound. 

Since $R$ is real on the real line, the coefficients in its Laurent expansion about $\infty$ are all real. But then, on the other hand, since $R$ is purely imaginary on the imaginary axis, there can be no even terms in the Laurent expansion. Hence 
\begin{equation} \label{eq:Rsum} R(z)=\sum_{k=0}^\infty \frac{c_k}{z^{2k+1}}, \end{equation}
which converges absolutely when $|z|>a_p$.

It will be convenient to represent $K$ and $R$ in \eqref{eq:repr} in terms of Laplace transforms. To this end, we observe that
\[ K(z)=\frac{2}{\pi} \int_{t>a_p} \frac{z\omega(t)}{z^2+t^2} \dd t=
\frac{2}{\pi}\int_{t>a_p} \omega(t) \left(\int_0^{\infty} e^{-z \xi} \cos(t\xi) \dd \xi \right)  \dd t , \quad \re z >0,\]
since $\omega$ is an even function. By Fubini's theorem, we may change the order of integration and get
\[ K(z)= \int_0^{\infty} e^{-z \xi} \left(\frac2\pi\int_{t>a_p} \omega(t) \cos(t\xi) \dd t \right)  \dd \xi , \quad \re z >0,\]
where the inner integral is an even function analytic in the strip 
$|\im \xi|<2\pi$. Writing also
\[ R(z)= \int_0^{\infty} \left(\sum_{k=0}^\infty \frac{c_k}{(2k)!}\xi^{2k} \right) e^{-z\xi} \dd \xi, \]
which holds when $\re z>a_p$, we obtain the following lemma. 
\begin{lemma}\label{lem:Laplace}
There exists an even function $B$ analytic in the strip $|\im \xi|<2\pi$ such that
\begin{equation}\label{eq:Laplace} \varrho_p(z)=z+\tfrac12-\tfrac1p+\int_0^\infty e^{-z\xi} B(\xi) \dd \xi, \quad \re z >a_p, \end{equation}
where $|B(\xi)|\le C_{\varepsilon} e^{(a_p+\varepsilon)|\xi|}$ in every smaller closed strip.
\end{lemma}
Here the exponential bound follows from the fact that $\sum_k c_k\xi^{2k}/(2k)!$ is an entire function of exponential type at most $a_p$, since $\limsup_{k\to\infty}|c_{k}|^{1/(2k+1)}\le a_p$.

\section{Analyticity of the Fourier transform}\label{sec:fourier}

\subsection{Representation of $\varphi_p$ in terms of $\varrho_p$}
Differentiating the identity $\Upsilon_p (\varrho_p(x))=\Psi_p(x)$ and using that $\Upsilon_p'=p\ell_p/H_p$ and $\Psi_p'=\mathscr M_p/G_p$, we find that
\begin{equation} \label{eq:diffrho} \varrho_p'(x)=\frac{\mathscr{M}_p H_p(\varrho_p(x))}{p\ell_p G_p(x)}.\end{equation}
Here and elsewhere, we assume that $x$ is not a zero of $\varphi_p$ and interpret $G_p$ and $H_p$ on the real line in terms of their boundary limits. Invoking again the identity $\Upsilon_p (\varrho_p(x))=\Psi_p(x)$ along with \eqref{eq:L-formula} and \eqref{p:eq:periodic}, we also have
\begin{equation}\label{eq:identity} \frac{G_p(x)}{x^2 \varphi_p^p(x)}=\frac{H_p(\varrho_p(x))}{\sin^p(\pi \varrho_p(x))}.\end{equation}
When $x>a_p$ and $x$ is not a zero of $\varphi_p$,  \(\sin(\pi\varrho_p(x))\) and \(\varphi_p(x)\)
have the same sign and \(\varrho_p'(x)>0\). Eliminating \(G_p(x)/H_p(\varrho_p(x))\), we may write
\begin{equation} \label{eq:varphi} \varphi_p(x)= \alpha_p\, x^{-\frac{2}{p}} (\varrho_p'(x))^{-\frac1p} \sin(\pi \varrho_p(x)), \quad \alpha_p\coloneqq  \left(\frac{\mathscr M_p}{p\ell_p}\right)^{\frac1p}. \end{equation}
Now writing $\varrho_p(z)=z+b(z)$ and setting
\begin{equation}\label{a:eq:A}
 A_\pm(z)\coloneqq \left(1+b'(z)\right)^{-1/p}e^{\pm i \pi b(z)} ,
\end{equation}
we obtain, by analytic continuation,
\begin{equation}\label{a:eq:amplitude}
 \varphi_p(z)=\frac{\alpha_p}{2i}z^{-\frac2p}
 \left[e^{i\pi z}A_+(z)-e^{-i\pi z}A_-(z)\right], \quad z\in \Omega_p ,
\end{equation}
where the branch of $z^{-2/p}$ is positive for real $z>a_p$.

\begin{lemma}\label{a:lem:amplitudes}
There are functions \(T_\pm\) holomorphic in $|\im \xi|<2\pi$, of at most
exponential growth on every smaller closed strip, such that
\begin{equation}\label{a:eq:amplitude-Laplace}
 z^{-\frac2p}A_\pm(z)=\frac{e^{\pm i\pi(\frac12-\frac1p)}}{\Gamma(\frac2p)}
 \int_0^\infty e^{-z\xi}\,\xi^{\frac2p-1}\,T_\pm(\xi)\dd \xi, \quad \re z>a_p+\pi . \end{equation}
The functions $T_{\pm}$ satisfy
\begin{equation}\label{a:eq:T-symmetry}
 T_\pm(0)=1,\quad T_+(-\xi)=T_-(\xi)=\overline{T_+(\overline \xi)}.
\end{equation}
\end{lemma}
\begin{proof}
Since $b'(z)=O(1/|z|^2)$, we have
\begin{equation} \label{eq:Apm} A_\pm(z)=e^{\pm i\pi(\frac12-\frac1p)}\sum_{n=0}^\infty \binom{-1/p}{n}[b'(z)]^n \sum_{m=0}^\infty \frac{(\pm i\pi)^m}{m!} \Big[b(z)-\frac12+\frac1p\Big]^m \end{equation}
when $z$ is sufficiently large. To write this expression as a Laplace transform, we define, for analytic functions in $|\im \xi|<2\pi $, the convolution
\[ (f*g)(\xi) \coloneqq \int_0^\xi f(t)g(\xi-t)\dd t,\] where the integration is along the line segment from $0$ to $\xi$. The notation $f^{\ast n}$ denotes the $n$-fold convolution of $f$ with itself for $n\ge 1$.  We set \(B_1(t)\coloneqq -tB(t)\) so that \(b'(z)=\int_0^\infty e^{-z\xi} B_1(\xi) \dd \xi\), and
define
\begin{align*}
 e_\pm(\xi)&\coloneqq \sum_{n\ge 1}\frac{(\pm i\pi)^n}{n!}B^{*n}(\xi),\qquad
 d(\xi)\coloneqq \sum_{n\ge 1}\binom{-1/p}{n}B_1^{*n}(\xi),
 \qquad a_\pm\coloneqq d+e_{\pm}+d*e_\pm .
\end{align*}
Using the bound \(|B(\xi)|\le Ce^{(a+\varepsilon)|\xi|}\), which holds in smaller closed strips, we get by induction 
\begin{equation}\label{a:eq:convolution-bounds}
 |B^{*n}(\xi)|\le C_{\varepsilon} ^ne^{(a+\varepsilon)|\xi|}\frac{ |\pi \xi|^{n-1}}{(n-1)!},\qquad
 |B_1^{*n}(\xi)|\le C_{\varepsilon}^ne^{(a+\varepsilon)|\xi|}\frac{|\xi|^{2n-1}}{(2n-1)!}.
\end{equation}
It follows that $a_{\pm}(\xi)$ and $d(\xi)$ are analytic and bounded by a constant times $e^{(a_p+\pi+\varepsilon)|\xi|}$ in all closed sub-strips of the strip $|\im \xi|<2\pi$. Moreover, using Fubini's theorem and the convolution rule for Laplace transforms, we may rewrite \eqref{eq:Apm} as
\[ A_{\pm}(z)=e^{\pm i\pi(\frac12-\frac1p)}\left(1+ \int_0^\infty e^{-z\xi} a_{\pm}(\xi) \dd \xi \right) \]
for $\re z>\pi+a$. Since the Laplace transform of $\xi^{r-1}$
is $\Gamma(r) z^{-r}$, we therefore get
\[ z^{-\frac{2}{p}}A_\pm(z)=\frac{e^{\pm i\pi(\frac12-\frac1p)}}{\Gamma(\frac2p)}
 \int_0^\infty e^{-z\xi} \left(\xi^{\frac2p-1}+\int_0^\xi (\xi-t)^{\frac2p-1} a_{\pm}(t) \dd t \right) \dd\xi ,\]
 and so \eqref{a:eq:amplitude-Laplace} holds with
 \begin{equation} \label{eq:Tpm} T_{\pm}(\xi)\coloneqq 1+ \xi \int_0^1(1-t)^{\frac2p-1}a_\pm(\xi t)\dd t.\end{equation}
Finally, since \(B\) is even, $e_{+}(-\xi)=-e_-(\xi)$, and since 
$B_1$ is odd, $d$ is odd. This implies that 
\(a_+(-\xi)=-a_-(\xi)\). Moreover, since both $B$ and $B_1$ are real, we also have \(a_-(\xi)=\overline{a_+(\bar \xi)}\). Plugging these identities into 
\eqref{eq:Tpm}, we obtain \eqref{a:eq:T-symmetry}.
\end{proof}
Besides the trivial case $p=2$, the most favorable situation occurs when $p=1$. Indeed, recalling the definition of $\Phi$ from \eqref{eq:Phi}
and using the identity (7.1) of \cite{BORS}, we obtain the remarkable relation
\begin{equation} \label{eq:remarkable} iA_+(z) = \Phi^2\Big(\frac{\mathscr M_1}{2\pi i z}\Big) \end{equation}
in this case.
\subsection{The Fourier transform of $\varphi_p$}
We will now deduce a formula for the Fourier transform of $\varphi_p$. In other words, we will identify a function $\widehat{\varphi}_p$ on $[0,\pi]$ such that
\[ \varphi_p(x)=\frac{1}{\pi} \int_0^{\pi} \widehat{\varphi}_p(\xi) \cos(\xi x) \dd \xi .\]
We start from \eqref{a:eq:amplitude} and Lemma~\ref{a:lem:amplitudes} and make the following observation. If we could move the line of integration in 
\eqref{a:eq:amplitude-Laplace} to $\pm i\pi +[0,\infty)$, then the complex exponentials $e^{\pm i \pi z}$ would be canceled by exponentials factored out from the integrals. When doing this, by Cauchy's theorem and an approximation argument around $0$, we need to account for the integrals 
\[ e^{i\pi(\frac12-\frac1p)} i^{\frac2p}\int_{0}^{\pi} e^{-izs} s^{\frac2p-1}T_+(is) \dd s  \quad \text{and} \quad  e^{-i\pi(\frac12-\frac1p)} (-i)^{\frac2p}\int_{0}^{\pi} e^{izs} s^{\frac2p-1} T_-(-is) \dd s .  \]
Taking into account that $T_-(-is)=T_+(is)$, we therefore see, with 
\[ 
 E(z)\coloneqq \frac{\alpha_p}{\Gamma(\frac2p )}
 \int_0^\pi s^{\frac2p-1}T_+(is)\cos((\pi-s)z)\dd s ,
\]
that 
\begin{equation}\label{a:eq:R-Laplace}
 \varphi_p(z)-E(z)
 =\frac{\alpha_p}{2i\Gamma(\frac2p)}\int_0^\infty e^{-zt} F(t)\dd t,
\end{equation}
where
\[
 F(t)\coloneqq e^{i\pi(\frac12-\frac1p)}(t+i\pi)^{\frac2p-1}T_+(t+i\pi)
       -e^{-i\pi(\frac12-\frac1p)}(t-i\pi)^{\frac2p-1}T_-(t-i\pi).
\]
The function $\varphi_p-E$ is an even entire function of exponential type at most $\pi$. By the integral representation and the exponential boundedness of $F$, $\varphi_p(re^{i\theta})-E(r e^{i\theta})\to 0$ when $r\to \infty$ whenever $0<|\theta|<\frac{\pi}2$. The Phragmén--Lindel\"{o}f principle then implies that $\varphi_p-E$ is a bounded function and thus constant by Liouville's theorem. Since $\varphi_p(x)-E(x)\to 0$ when $x\to + \infty$, we have therefore proved the following.
\begin{lemma}\label{a:lem:remainder}
We have 
\begin{equation}\label{a:eq:exact-cosine}
 \varphi_p(z)=\frac{\alpha_p}{\Gamma(\frac2p)}
 \int_0^\pi s^{\frac2p-1}T_+(is)\cos((\pi-s)z)\dd s .
\end{equation}
\end{lemma}
We conclude that 
\begin{equation} \label{eq:Fourier} \widehat{\varphi}_p(\xi)=\frac{\alpha_p \pi }{\Gamma(\frac2p)}(\pi-\xi)^{\frac2p-1}T_+(i(\pi-\xi)).\end{equation}
for $0\le \xi <\pi$. Note the explicit expression for $\widehat{\varphi}_1$ from \cite[Theorem 1.3]{BORS} may be recovered from this formula, if we take into account \eqref{eq:remarkable}.

 \subsection{Analytic continuation of \((\pi^2-\xi^2)^{1-\frac2p}\,\widehat{\varphi}_p(\xi)\)}
The proof of Lemma~\ref{a:lem:remainder} shows that $F\equiv 0$ and so
\[ e^{i\pi(\frac12-\frac1p)}(t+i\pi)^{\frac2p-1}T_+(t+i\pi)
       =e^{-i\pi(\frac12-\frac1p)}(t-i\pi)^{\frac2p-1}T_-(t-i\pi), \quad t>0.\]
By the identity $T_-(\xi)=T_+(-\xi)$, this can be written as 
\[ (\pi-it)^{\frac2p-1}T_+(i(\pi-it))
       =(\pi+it)^{\frac2p-1}T_+(i(\pi+it)).\]
       Hence, by the identity theorem, the function
\[
 h(s)\coloneqq s^{\frac2p-1}T_+(is),\qquad 0<\re s<2\pi,
\]
satisfies the symmetry condition
\begin{equation}\label{a:eq:reflection-h}
 h(s)=h(2\pi-s),\qquad 0<\re s<2\pi .
\end{equation}
Since $\widehat{\varphi}_p$ is an even function, this implies in particular that \eqref{eq:Fourier} holds on the whole interval $(-\pi,\pi)$.

We may now establish the desired analytic continuation of the Fourier transform. By \eqref{eq:Fourier},
\[ (\pi^2-\xi^2)^{1-\frac2p}\widehat{\varphi}_p(\xi)=\frac{\alpha_p \pi }{\Gamma(\frac2p)}(\pi+\xi)^{1-\frac2p}T_+(i(\pi-\xi)).\]
Here the right-hand side is analytic in the strip 
$-\pi< \re\xi <3 \pi$. By the symmetry condition \eqref{a:eq:reflection-h}, this function extends to an analytic function in the strip $|\xi|<3\pi$, which is positive at $\xi=\pi$ by Lemma~\ref{a:lem:amplitudes}. 
When $2/p$ is an integer, $T$ is an entire function of exponential type because the function $K$ in the representation \eqref{eq:repr} vanishes. We conclude that the part of Theorem~\ref{thm:analyticity} dealing with analytic continuation has been established.

\begin{figure}[!ht]
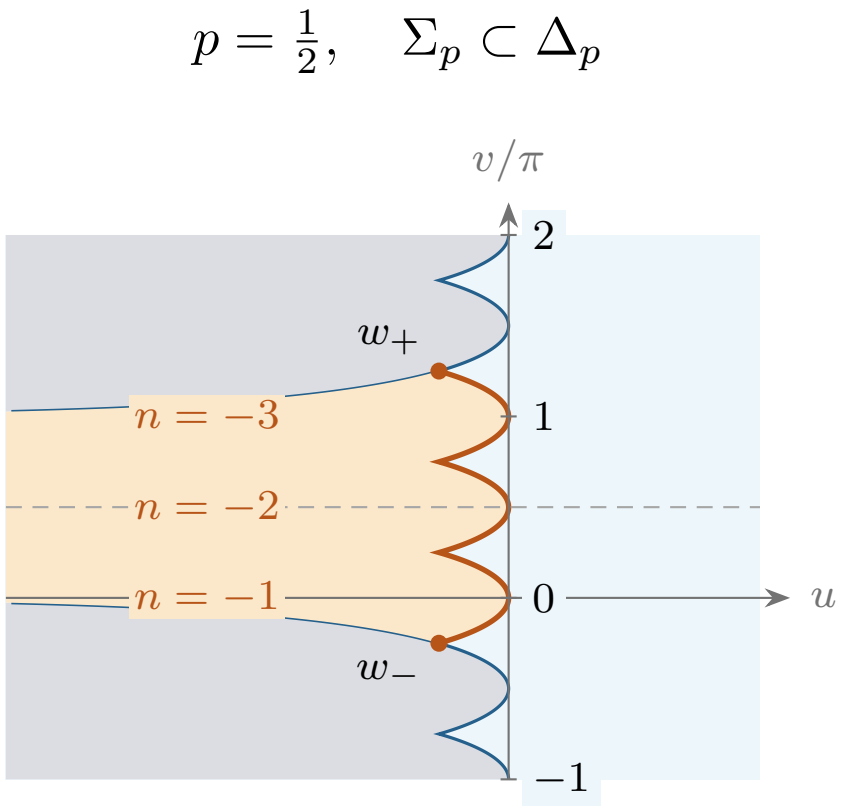

\centering

\caption{For \(p=\tfrac12\), blue denotes the periodic image \(\Sigma_p\),
orange denotes \(\Delta_p\setminus\Sigma_p\), and grey denotes the complement
of \(\Delta_p\). The three orange arcs indexed by \(n=-1,-2,-3\) join
\(w_-=-\tfrac12\log 2-i\pi/4\) to \(w_+=\overline{w_-}+i\pi\).}
\label{fig:conformal-inclusion}
\end{figure}

\section{Absolute monotonicity of the Fourier transform for 
\texorpdfstring{$p>2$}{p>2}}\label{sec:positivity}

We now present a particularly simple and clean argument showing that $\widehat{\varphi}$ is absolutely monotonic on $[0,\pi)$ when $p>2$.

We introduce the function
\[ J_p(z)\coloneqq \frac{\varphi_p(z) e^{i\pi\varrho_p(z)}}{\sin(\pi\varrho_p(z))}, \]
which is analytic in the closed right half-plane minus $0$. Indeed, $\sin(\pi\varrho_p(z))$ has no other zeros in the closure of the right half-plane than $\tau_1, \tau_2, \ldots$, because 
\begin{equation} \label{eq:imL} \im \Upsilon_p(iy)=(p-1)\frac{\pi}2. \end{equation}
By \eqref{u:eq:W}, we have \(\Psi_p(z)=\log z+O(1)\) as \(z\to 0\), while the periodic counterpart of \eqref{eq:largep}, combined with \eqref{p:eq:periodic}, gives \(\Upsilon_p(z)=(p-1)\log z+O(1)\). Since \(\varrho_p(z)\to0\) as \(z\to0\) in the closed first quadrant, we deduce from the identity \(\Upsilon_p(\varrho_p(z))=\Psi_p(z)\) that
\(
|\varrho_p(z)|\asymp |z|^{1/(p-1)}
\)
when $z\to 0$.
Hence, by the definition of \(J_p\),
\begin{equation} \label{eq:Jp0} |J_p(z)|=O(|z|^{-1/(p-1)}), \quad  z\to0.
\end{equation}
Note that, by \eqref{eq:varphi}, 
\[ J_p(z)=\alpha_pz^{-2/p}(\varrho_p'(z))^{-1/p}e^{i\pi\varrho_p(z)}, \] whence, by Lemma~\ref{lem:Laplace},
\begin{equation} \label{eq:estlarge} |J_p(z)|\le C|z|^{-\frac2p} e^{-\pi \im z}\end{equation}
when $|z|\ge 1$ and $z$ is in the closure of the first quadrant.

Since $\varphi_p(x)=\im J_p(x)$,  we may write
\[ \widehat{\varphi}_p(\xi)=2\lim_{R\to \infty} \im \int_0^R 
J_p(x) \cos(\xi x) \dd x. \]
We move this integral to the imaginary axis, so that we get
\[ \widehat{\varphi}_p(\xi) = 2 \int_0^\infty \re J_p(iy)\cosh(\xi y) \dd y, \quad |\xi|<\pi. \]
This is justified by \eqref{eq:Jp0} and \eqref{eq:estlarge}. 
To finish the proof, it suffices to check that $\re J_p(iy)>0$. To this end, we observe that
\begin{equation} \label{eq:pos} \re J_p(iy)= \varphi_p(iy)\frac{\sin(2u)}{\cosh(2v)-\cos(2u)}, \quad \pi \varrho_p(iy)=u+iv.\end{equation}
We have plainly $v>0$, and  $0< u < \frac{\pi}2$ holds because of \eqref{eq:imL} and the additional fact that
\[ 
\im \Upsilon_p\big(\frac12+iy\big)=-\frac{\pi}{2}.\]
We conclude that $\re J_p(iy)>0$ by \eqref{eq:pos}.

\section{The zero expansion and its domain of convergence}\label{sec:zeros}
We start with the case $2/p=N\ge 2$. To get a power series for $\tau_n$ in terms of $n+\tfrac1p-\tfrac12$, we take a slightly different point of view than before. We replace $\varrho_p$ by the map
\[ \mu_p(z)\coloneqq \Psi_p^{-1}\big(\Upsilon_p \big(z-\tfrac1p+\tfrac12\big)\big), \]
which we may think of as a symmetrized inverse of $\varrho_p$. We see that $\mu_p(n+\tfrac1p-\tfrac12)=\tau_n$. Since $\Sigma_p \subset \Delta_p$ in this case, $\mu_p$ is a univalent map from $\mathbb H$ to $\mathbb H$.
We see that $\mu_p$ continues analytically across the real line for $|z|>\frac1p-\frac12$. Thus, by Schwarz reflection, $\mu_p$ continues analytically to the lower half-plane. This implies that $\mu_p$ has a  Laurent series that converges when $|z|>\frac1p-\frac12$. In fact,
since $\mu_p(z)\to z $ when $z\to \infty$, the Herglotz representation of $\mu_p$ (see \cite[Section 3.4]{Teschl}) must take the form
\[ \mu_p(z)=z+\frac{1}{\pi} \int_{-(\frac1p-\frac12)}^{\frac1p-\frac12}
\frac{\im \mu_p(x)}{x-z} \dd x = z-\frac{2}{\pi z}\int_{0}^{\frac1p-\frac12}
\frac{\im \mu_p(x)}{1-\frac{x^2}{z^2}} \dd x,\]
where we in the last step used that $\im\mu_p(x)$ is an even function.
From this formula it is clear that all the coefficients in the Laurent series are strictly positive.

We turn to the case $2/p\neq N$. Lemma~\ref{lem:Laplace} yields an asymptotic expansion of the zeros, by repeated integration by parts. Thus $\tau_n-(n+\tfrac1p-\tfrac12)$ is expanded in terms of odd powers of $1/\tau_n$ which can successively be transformed into an expansion in terms of odd powers of $1/(n+\tfrac1p-\tfrac12)$, as required. To see that the latter asymptotic expansion yields a power series with radius of convergence $0$, we argue as follows. Write $\xi \coloneqq 1/(\varrho_p(z)+\frac1p-\frac12)$ and $ \eta\coloneqq 1/z$ so that \eqref{eq:Laplace} can be written as 
\[ \xi=\frac{\eta}{1+K(\eta)}=g(\eta), \]
where $K$ is analytic and $O(\eta^2)$ in a small sector centered at $0$. 
If the inverse map $g^{-1}$ extends to be analytic at $0$, then so does $g$. But this is impossible since, by lack of symmetry, $\varrho_p$ is not analytic in any domain $|z|>R$. Here we tacitly used the identity theorem which shows that a power series expansion of the zeros must be unique.

\end{document}